\documentclass[11pt]{amsart}
\usepackage[letterpaper, left=2.5cm, right=2.5cm, top=2.5cm,
bottom=2.5cm,dvips]{geometry}

\newtheorem{theorem}{Theorem}[section]
\newtheorem{proposition}[theorem]{Proposition}
\newtheorem{lemma}[theorem]{Lemma}
\newtheorem{corollary}[theorem]{Corollary}

\theoremstyle{definition}
\newtheorem{definition}[theorem]{Definition}
\newtheorem{example}[theorem]{Example}

\theoremstyle{remark}
\newtheorem{remark}[theorem]{Remark}

\numberwithin{equation}{section}

\usepackage{graphicx}
\usepackage{svg}
\usepackage{wrapfig}
\usepackage{amsthm}
\usepackage{mathtools}
\usepackage{amssymb}
\usepackage{listings}
\usepackage{mathrsfs}
\usepackage{mdframed}
\usepackage{enumitem}
\setlist[enumerate]{label=(\alph*)}
\usepackage{xpatch}
\usepackage{colonequals}
\usepackage{setspace}
\usepackage{amsmath}
\usepackage{caption}
\usepackage[english]{babel}
\usepackage{csquotes}
\usepackage{multicol}
\usepackage[backend=biber,style=alphabetic]{biblatex}
\DeclareFieldFormat{postnote}{#1}
\usepackage[hidelinks]{hyperref}

\newif\ifCodexRevisionMarks
\CodexRevisionMarkstrue
\ifCodexRevisionMarks
  \usepackage[pdftex,rightbars,xcolor]{changebar}
  \definecolor{CodexRevisionText}{HTML}{003366}
  \definecolor{CodexRevisionRule}{HTML}{FF8C00}
  \cbcolor{CodexRevisionRule}
  \newenvironment{CodexBar}{\cbstart}{\cbend}
  \newenvironment{CodexRevision}{\cbstart\color{CodexRevisionText}}{\cbend}
  
\else

\fi

\makeatletter
\newcommand*{\rom}[1]{\text{\expandafter\@slowromancap\romannumeral #1@}}
\newcommand{\ie}{\text{i.\,e.\ }}

\newcommand{\Tr}{\text{Tr}}

\newcommand{\Fix}{\text{Fix}}
\newcommand{\dom}{\operatorname{dom}}
\newcommand{\Ran}{\text{Ran}}
\newcommand{\Std}{\text{Std}}
\newcommand{\perpR}{{\perp_\mathbb{R}}}

\DeclareMathOperator*{\slim}{{\text{s-lim}}}

\renewcommand{\Im}{\text{Im}}
\renewcommand{\Re}{\text{Re}}
\makeatother

\usepackage{tikz-cd}
\usetikzlibrary{calc,arrows.meta}

\tikzset{curve/.style={settings={#1},to path={(\tikztostart)
    .. controls ($(\tikztostart)!\pv{pos}!(\tikztotarget)!\pv{height}!270:(\tikztotarget)$)
    and ($(\tikztostart)!1-\pv{pos}!(\tikztotarget)!\pv{height}!270:(\tikztotarget)$)
    .. (\tikztotarget)\tikztonodes}},
    settings/.code={\tikzset{quiver/.cd,#1}
        \def\pv##1{\pgfkeysvalueof{/tikz/quiver/##1}}},
    quiver/.cd,pos/.initial=0.35,height/.initial=0}

\newcommand{\authorcontactemail}[1]{\href{mailto:#1}{\nolinkurl{#1}}}

\makeatletter
\newcommand{\printauthorcontact}{%
  \begingroup
  \centering
  \urlstyle{same}%
  \def\author##1{}%
  \def\address##1##2{{\small\@ifnotempty{##1}{(##1) }##2\par}}%
  \def\email##1##2{{\footnotesize\@ifnotempty{##1}{(##1) }##2\par}}%
  \addresses
  \endgroup%
  \let\addresses\@empty 
}
\makeatother

\title{Split properties for standard subspace inclusions}
\author{Gandalf Lechner, Andreas Rothemund}
\address{Department of Mathematics, FAU Erlangen-Nürnberg}
\email{\authorcontactemail{gandalf.lechner@fau.de}\enspace\(\cdot\)\enspace
  \authorcontactemail{andreas.rothemund@fau.de}\\
\vspace*{3mm}{\em\normalsize --- preliminary version ---}}
\date{24. December 2026}

\begin{document}

\begin{abstract}
  Several split properties of inclusions $K\subset H$ of standard subspaces are discussed and their interrelations are clarified. For inclusions satisfying $K\cap H'=\{0\}$, a sufficient condition for the split property which is strictly weaker than modular nuclearity is derived and applied to endomorphisms of the irreducible non-degenerate standard pair.
\end{abstract}

\maketitle
\printauthorcontact

\footnotesize
\tableofcontents
\normalsize
\section{Introduction}

An inclusion of von Neumann algebras \(A \subseteq B\) is called split if there exists
 an intermediate type \rom{1} factor \(A \subseteq L \subseteq B\). 
 Split inclusions have been developed by Doplicher and Longo in the eighties 
\cite{DL84}, and, together with Jones' subfactor theory \cite{Jo83}, constitute one of the few classes of inclusions of von Neumann algebras that can be handled systematically. The split property was originally motivated from quantum field theory, where its significance is to express a strong form of statistical independence between $A$ and $B'$ \cite{Buchholz:1974-2,FlorigSummers:1997}. By now, it has found many further applications -- see
\cite{Wer87,KLM01,BL04,Mat13,MTW18,LX21,Oga21,CM26,Reh25} for a sample of a large body of literature.

The split property is known to be closely linked to tensor product factorizations of $A\vee B'$, and nuclearity properties of operators associated with the modular data of the inclusion \cite{BDL90}. As the modular data of a von Neumann algebra $A$ with standard vector $\Omega$ are completely encoded in its standard subspace $H:=\overline{A_{\rm sa}\Omega}$, it is natural to ask whether a meaningful split property exists also for standard subspaces (see Section~\ref{sec:Preliminaries} for the main definitions regarding standard subspaces, and \cite{CLL26} for a textbook introduction to the subject).

By passing to the second quantization von Neumann algebra ${\mathcal R}(H)$ of a standard subspace $H$ (see \cite{Araki:1963,LRT78}), one may define the Murray--von Neumann type of $H$ as that of ${\mathcal R}(H)$ \cite{FG94}. Hence a possible definition of a split inclusion of standard subspaces is to ask for an interpolating factorial type I space. Some investigations from this point of view can be found in \cite{Morinelli:2018,LX21,CL25}, but in contrast to the von Neumann algebraic picture, so far no rich theory exists.

In this article, we have a closer look at split inclusions of standard subspaces. We begin by recalling the necessary definitions and results about standard subspaces and (quasi--)split inclusions of von Neumann algebras in Section~\ref{sec:Preliminaries}. We then explain that for an inclusion $K\subset H$ of standard subspaces, there are several natural split properties: The {\em split property} mentioned above, the {\em Fock split property}, given by the split property for the associated inclusion ${\mathcal R}(K)\subset {\mathcal R}(H)$ of second quantized von Neumann algebras (Definition \ref{definition: split Fock-split}), the {\em Fock quasi-split property}, meaning that ${\mathcal R}(K)\subset {\mathcal R}(H)$ is quasi split, and the {\em quasi-split property} for standard subspaces (Definition \ref{definition: quasi-split}). The latter property is inspired by the relation between standard subspaces and second quantized von Neumann algebras, which takes direct sums to tensor products. It asks $K\cap H'=\{0\}$ and the product $E_KE_{H'}$ of the real orthogonal projections onto $K$ and $H'$ to be Hilbert-Schmidt.

A main result of this article is the clarification of the relations between these four properties, which can be summarized as
\begin{align*}
  \text{split} \iff \text{Fock split}
  \iff
  \text{Fock quasi-split}
  \implies
  \text{quasi-split}.
\end{align*}
These equivalences are proven in Theorem~\ref{theo: new quasi-split Fock quasi-split relations} and hold in general, i.e. without assumptions of factoriality of $K,H$ or standardness of $K'\cap H$. We also discuss sufficient conditions that can be checked directly on the two subspaces:
If $K\cap H'=\{0\}$ and $E_KE_{H'}$ is trace class, then $K\subseteq H$
is split (Theorem~\ref{theo: new quasi-split Fock quasi-split relations}). This trace class condition is strictly weaker than the usual modular nuclearity condition, which requires $\Delta_H^{1/4}E_K$ to be trace class. Under the assumption $K\cap H'=\{0\}$ (which is automatic if $K$ or $H$ is factorial), we obtain the following implications (Corollary~\ref{theo: Modular nuclearity implies split properties}):
\[
  \setlength{\arraycolsep}{3pt}
  \begin{array}{@{}ccccccccc@{}}
    \Delta_H^{1/4}E_K\in\mathcal L^1 &\Longrightarrow&
    E_KE_{H'}\in\mathcal L^1 &\Longrightarrow& \text{split} \\[2pt]
    && \Downarrow && \Downarrow \\[2pt]
    && \Delta_H^{1/4}E_K\in\mathcal L^2 &\Longrightarrow&
    \text{quasi-split} &\Longleftrightarrow&
    E_KE_{H'}\in\mathcal L^2 &\Longrightarrow&
    \Delta_H^{1/4}E_K\in\mathcal L^4 .
  \end{array}
\]
Here ${\mathcal L}^p$ denotes the $p$-Schatten ideal of the underlying real Hilbert space.

For an endomorphism of the irreducible non-degenerate standard pair given by a symmetric
inner function $\varphi$ on the strip $S_\pi$ \cite{LW11}, integrability of $\varphi$ on the midline ${\mathbb R}+\frac{i \pi}{2}$ of the
strip is shown to imply that $\varphi H_0\subseteq H_0$ is split
(Theorem \ref{theorem: sufficient condition for Fock split using EKEH' condition}). This also leads to an example where this criterion applies although modular nuclearity fails (Corollary \ref{corollary: irreducible standard pair inclusion which is 1 quasi-split but not 1-nuclear}).

\medskip

This preliminary version will be extended in a second version.

\section{Preliminaries}\label{sec:Preliminaries}
In the following \(\mathcal{H}\) will denote a complex Hilbert space if not stated otherwise. Often we will consider \(\mathcal{H}\) as a real Hilbert space with respect to \(\Re \langle \cdot, \cdot \rangle\) and use the same notation.
\subsection{Basics about standard subspaces}
To make the reader familiar with the basic tools used in standard subspace analysis a short introduction is given here,
but a more detailed presentation with proofs is in \cite{CLL26}.
\begin{definition}
  A standard subspace is a real linear, closed subspace \(H \subset \mathcal{H}\), which is cyclic (\(\overline{H + iH} = \mathcal{H}\)) and separating (\(H \cap iH = \{0\}\)).
  The set of standard subspaces on given \(\mathcal{H}\) will be denoted by \(\Std(\mathcal{H})\).
\end{definition}

In the following \(K\) and \(H\) will denote standard subspaces if not noted otherwise.
The symplectic complement of \(H\) is defined as
\[
H' \coloneqq \{v \in \mathcal{H}\ |\ \Im \langle v, h \rangle = 0\ \forall h \in H\},
\]
which is again a standard subspace and one has \((H')' = H\). Motivated by von Neumann algebras we call \(H\) factorial if and only if the center \(\mathcal{Z}(H) \coloneqq H \cap H'\) is \(\{0\}\) and abelian if and only if \(H \subseteq H'\) (equivalently \(H = H'\)).
The Tomita operator for a given standard subspace \(H\) is the closed, antilinear involution
\[
S_H: H + iH \to H + iH,\qquad h_1 + ih_2 \mapsto h_1 - ih_2.
\]
As usual in the polar decomposition \(S_H = J_H\Delta_H^{1/2}\) the operator \(J_H\) is called modular conjugation and \(\Delta_H\) the modular operator of \(H\). They satisfy
\[
J_{H'} = J_{H} = J_{H}^* = J_{H}^{-1},\ \ \ \ \Delta_{H'} = \Delta_H^{-1} = J_H\Delta_HJ_H.
\]
Further
\(
J_H H = H'.
\)
One can view a standard subspace \(H\) as a real Hilbert space with respect to the real part of the scalar product \(\Re \langle \cdot, \cdot \rangle\).
Then one can consider the real linear, real orthogonal projection with range \(H\), which will be denoted by \(E_H: \mathcal{H} \to \mathcal{H}\). It is related to the modular data of $H$ by \cite{FiglioliniGuido:1994}
\begin{equation}\label{equation: projection in terms of modular data}
  E_H = (1+S_H)(1+\Delta_H)^{-1}.
\end{equation}
For our analysis on inclusions later, these projections will be very important as products \(E_XE_Y\) encode geometric information about two subspaces \(X,Y\subset\mathcal H\) (Section~\ref{sec: quasi split inclusions} will introduce angles between subspaces).
For completeness we also mention the cutting projection \(P_H\). For a given factorial \(H\) it is defined by \cite{CiolliLongoRuzzi:2019}
\[
P_H: H + H' \to H + H',\ \ h + h' \mapsto h,
\]
which is a densely defined, closed, real linear operator but unbounded in general.
One has
\[
P_H = \overline{(1+S_H)(1-\Delta_H)^{-1}}.
\]
Hence \(P_H\) is bounded if and only if \(1 \notin \sigma(\Delta_H)\) (\ie \(\Delta_H\) has a spectral gap) which is equivalent to \(H + H' = \mathcal{H}\).
\\[2mm]
The polarizer for \(H\) is the unique bounded, real linear operator \(D_H: H \to H\) such that
\[
\Im \langle h_1,h_2 \rangle = \Re \langle h_1, D_Hh_2\rangle\ \ \forall h_1,h_2 \in H.
\]
One easily observes
\[
D_H = -E_Hi\big|_H = i \frac{\Delta_H - 1}{\Delta_H + 1}\Big|_H.
\]
Further \(\ker D_H = H \cap H'\) and in case \(H\) is a factor one has
\[
D_H^{-1} = P_Hi\big|_{\Ran (D_H)} = -i \frac{\Delta_H + 1}{\Delta_H - 1}\Big|_{\Ran (D_H)},
\]
which is bounded if and only if \(P_H\) is bounded.
\begin{remark}\label{remark: polarizer surjective iff spectral gap}
  In the factorial case the open mapping theorem yields, that
the surjectivity of \(D_H\) implies \(\Delta_H\) has a spectral gap at 1.
Conversely if \(\Delta_H\) has a spectral gap at 1 we know \(P_H\) is defined everywhere and so \(D_H^{-1} = P_Hi\big|_H\) is as well. Hence for any \(x \in H\)
\[
x = D_HD_H^{-1}x \in \Ran (D_H).
\]
\end{remark}
For more information on the polarizer see \cite{Lon22}.
As we'll need them later, we briefly introduce the trace ideals \(\mathcal{L}^p\) as spaces of operators here.
A complex linear operator \(T\) is said to be in \(\mathcal{L}^p(\mathcal{H}), p \in (0, \infty)\) if and only if there exists a sequence \((\lambda_n)_n \subset \mathbb{C}\) and two orthonormal sequences of vectors \((e_k)_k, (f_k)_k \subset \mathcal{H}\) such that \(\sum_n |\lambda_n|^p < \infty\) and
\[
T v = \sum_n \lambda_n\langle e_n,v\rangle f_n,  \ \ v \in \mathcal{H}.
\]
One has \(T \in \mathcal{L}^p\) if and only if \(\Tr(|T|^p) < \infty\). Set \(\|T\|_p \coloneqq \Tr(|T|^p)^{1/p} = \|(\lambda_n)_n\|_p\).
One analogously defines the spaces for real linear operators with respect to a real scalar product.
For more on trace ideals see for example \cite{Si79}.
Note that a complex linear operator is \(\mathcal{L}^p\) as a complex operator if and only if it is in \(\mathcal{L}^p\) as a real linear operator \cite[2.2]{LX20}.
The operators in \(\mathcal{L}^1\) are called trace class and those in \(\mathcal{L}^2\) are called Hilbert-Schmidt.
\subsection{Type \rom{1} standard subspaces}
As type \rom{1} factorial subspaces will be the crucial objects of interest later when analysing split inclusions, some facts are collected here.
Usually for a given standard subspace \(H \subseteq \mathcal{H}\) one associates to it the von Neumann algebra \(\mathcal{R}(H)\) which is generated by the Weyl unitaries \(\{W(h)\ |\ h \in H\}\)
acting on the bosonic Fock space \(\mathcal{F}_+(\mathcal{H})\) (see \cite{LRT78}) and then defines the type to be the Murray--von Neumann type of \(\mathcal{R}(H)\):
\begin{definition}
  The type of a standard subspace \(H \subset \mathcal{H}\) is defined as the type of the second quantisation von Neumann algebra \(\mathcal{R}(H) \subset \mathcal{B}(\mathcal{F}_+(\mathcal{H}))\).
\end{definition}
Araki showed only type \rom{1} and type \rom{3} standard subspaces exist \cite{Ara64}.
We mention known results describing the type only using standard subspace information (see \cite{FG94}, \cite{LX20} for the original proofs. The extension of the results about factorial spaces to the case \(\dim \mathcal{Z}(H) < \infty\) is easy by decomposing \(H\) in its factorial and abelian part \cite[1.2.11]{CLL26}):
\begin{theorem}\label{th: type one equivalent conditions}
  For a standard subspace \(H \subseteq \mathcal{H}\) with \(\dim \mathcal{Z}(H) < \infty\) the following are equivalent:
  \begin{enumerate}[noitemsep]
    \item \(H\) is type \rom{1}.
    \item \(\Delta_HE_{(0,1]}^{\Delta_H} \in \mathcal{L}^1\) is trace class\footnote{\(E^{\Delta_H}\) denotes the spectral measure of \(\Delta_H\).}.
    \item \(E_HE_{H'} \in \mathcal{L}^2(\mathcal{H})\).
    \item \([E_H,i]=E_Hi - iE_H \in \mathcal{L}^2(\mathcal{H})\).
  \end{enumerate}
\end{theorem}
The following construction gives rise to many concrete examples of standard subspaces with completely diagonalisable \(\Delta\)
and will be useful in the following results (also see \cite{FG94}).
\begin{example}\label{ex: discrete std subspaces}
  For \(k\in\mathbb N\cup\{\infty\}\), set \(I_k\coloneqq\{n\in\mathbb Z:1\le |n|<k\}\).
  Let \((a_n)_{1\le n<k} \subset (0, \infty)\) and choose a complex separable Hilbert space \(\mathcal{H}\) with orthonormal basis
  \((e_n)_{n \in I_k}\).
  Define \((\lambda_n)_{n \in I_k}\) by
   \[
    \lambda_n \coloneqq \begin{cases}
      a_n, & n > 0 \\
      a_{-n}^{-1}, & n < 0 \\
    \end{cases}
    \]
    and
    \begin{equation*}\label{eq: definition of delta and J for discrete spectrum}
          \Delta \coloneqq \sum_{n \in I_k} \lambda_n \langle e_n, \cdot \rangle e_n, \text{ and }
          J\Big(\sum_{n \in I_k}z_ne_n\Big) \coloneqq
          \sum_{n \in I_k}\overline{z_n}e_{-n}
    \end{equation*}
    with dense \(\dom(\Delta) \coloneqq \{w \in \mathcal{H}\ :\ \sum_{n\in I_k} \lambda_n^2|\langle e_n, w\rangle|^2 < \infty\}\).
    Easy calculations show that \(J\) is a conjugation and \(\Delta\) a positive selfadjoint operator with \(J\Delta J = \Delta^{-1}\).
    Indeed, on the common core spanned by the basis vectors we have
    \[
    J\Delta J e_n = J\Delta e_{-n} = \lambda_{-n}e_n
      = \lambda_n^{-1}e_n = \Delta^{-1}e_n,\qquad n\in I_k.
    \]
    Then \(H \coloneqq H_{(\lambda_n),(e_n)}  \coloneqq \Fix(J\Delta^{1/2})\) is a standard subspace,
  concretely given by:
  \[
  \begin{aligned}
    H &= \Big\{\sum_{n\in I_k} z_ne_n \in \dom(\Delta^{1/2})\ :\ z_{-n} = \sqrt{\lambda_n}\overline{z_n}\Big\}  \\
    &= \Big\{\sum_{n\in I_k} z_ne_n \in \mathcal{H}\ :\ z_{-n}  = \sqrt{\lambda_n}\overline{z_n}\ \land\  \sum_{n\in I_k} \lambda_n|z_n|^2 < \infty\Big\}.
  \end{aligned}
  \]
  As
  \(
      \Delta^{-1} = \sum_{n \in I_k} \lambda_n^{-1} \langle e_n, \cdot \rangle e_n,
  \dom(\Delta^{-1}) \coloneqq \{w \in \mathcal{H}\ :\ \sum_{n\in I_k} \lambda_n^{-2}|\langle e_n, w\rangle|^2 < \infty\}\)
one has
  \begin{gather*}
    H'
    = \Big\{\sum_{n\in I_k} z_ne_n \in \mathcal{H}\ :\ z_{-n}  = \sqrt{\lambda_n^{-1}}\overline{z_n}\ \land\  \sum_{n\in I_k} \lambda_n^{-1}|z_n|^2 < \infty\Big\}.
  \end{gather*}
\end{example}
\begin{example}
  Let \((e_n)_n\) be an orthonormal basis for \(\mathcal{H}\) and choose a sequence \((a_n)_n \subset (1, \infty)\) such that \(\sum_n a_n^{-1}\) converges.
  Then the space \(H_{(\lambda_n),(e_n)}\) in \ref{ex: discrete std subspaces} is type \rom{1} by \ref{th: type one equivalent conditions} and factorial.
\end{example}
\subsection{Split inclusions of von Neumann algebras}
Since we won't need many results about split inclusions of von Neumann algebras in our analysis on standard subspaces later, we will just give some basic results here.
\begin{definition}
  Let \(A \subseteq B\) be an inclusion of von Neumann algebras.
  \begin{enumerate}[noitemsep]
    \item The inclusion is said to be split if and only if there exists a type \rom{1} factor \(N\) such that \(A \subseteq N \subseteq B\).
    \item  The inclusion is said to be quasi-split if and only if there exists a type \rom{1} factor \(M\) such that \(A \otimes 1 \subseteq B \otimes M\) is split.
  \end{enumerate}
\end{definition}
In \cite{DL84} the theory was thoroughly developed.
Another result motivating our work later is the following:

\begin{lemma}\label{lem: equivalent property for VNinclusion to be quasi-split} \cite{DL83}
  Let \(A \subseteq B\) be an inclusion of von Neumann algebras. The following are equivalent:
  \begin{enumerate}[noitemsep]
    \item \(A \subseteq B\) is quasi-split.
    \item The map \(a \otimes b' \mapsto ab', a \in A, b' \in B'\) extends to an isomorphism of \(A \otimes B'\) onto \(A \vee B'\).
  \end{enumerate}
\end{lemma}
Further in many cases both split properties are actually equivalent:
\begin{theorem}\label{theo: VNQS and VNS equivalent conditions}[DL83]
  Let \(A \subseteq B\) be a quasi-split von Neumann algebra inclusion
  on a separable Hilbert space. If one of the following holds the inclusion is split:
  \begin{enumerate}[noitemsep]
    \item \(A = B\).
    \item \(A' \cap B\) is properly infinite.
    \item \(A' \cap B\) is in standard form.
    \item \(A\) and \(B\) are factors.
    \item Either \(A\) or \(B\) is a factor and both \(A\) and \(B\) have no type \rom{1} direct summand.
  \end{enumerate}
\end{theorem}
For more details we refer to \cite{DL83}, \cite{DL84}.
Furthermore, given a von Neumann algebra \(M \subseteq \mathcal{B}(\mathcal{H})\) with standard vector \(\Omega\) properties of the map
\[
M \ni x \mapsto \Delta_\Omega^{1/4} x\Omega \in \mathcal{H}
\]
(where \(\Delta_\Omega\) is the modular operator for the Tomita operator associated to \(M\) and \(\Omega\))
are reflected in an inclusion \(N \subseteq M\) being split.
In fact, if the restricted map
\[
N \ni x \mapsto \Delta_\Omega^{1/4} x\Omega \in \mathcal{H}
\]
is nuclear and $N,M$ are factors, the inclusion \(N \subseteq M\) is split. Conversely the inclusion being split ensures the map to be at least compact \cite{BDL90}.
This fact was used in \cite{CL25} to show that for standard subspaces \(K \subseteq H\), if the map
\(
\mathcal{H} \ni x \mapsto \Delta_H^{1/4}E_K x
\)
is trace class, and both $K$ and $H$ are type III factorial spaces, then the inclusion \(\mathcal{R}(K) \subseteq \mathcal{R}(H)\) is split. We will significantly strengthen this result and give a purely standard subspace theoretical proof.

\section{Split inclusions of standard subspaces}
Let's now finally look at inclusions of standard subspaces.
If not stated otherwise \(K\) and \(H\) are standard subspaces and in an inclusion \(K \subseteq H\) the smaller subspace will usually be \(K\).
\begin{definition}\label{definition: split Fock-split} Let \(K \subseteq H\) be an inclusion of standard subspaces of \(\mathcal{H}\).
  \begin{enumerate}[noitemsep]
    \item The inclusion is said to be {\it split} if and only if there exists a type \rom{1} factorial subspace \(L\) with \(K \subseteq L \subseteq H\).
    \item The inclusion is called {\it Fock split} if and only if \(\mathcal{R}(K) \subseteq \mathcal{R}(H)\) is split as an inclusion of von Neumann algebras.
  \end{enumerate}
\end{definition}
Obviously split implies Fock split. In \cite[2.14]{LX20} it is shown that if \(K\) and \(H\) are factorial and \(K' \cap H\) is standard, the converse holds. Later in \ref{theo: new quasi-split Fock quasi-split relations} we show that in general one has 
\[
K \subseteq H \text{ is split} \iff K \subseteq H \text{ is Fock split}.
\]

\subsection{Direct sum and tensor product inclusions}
As a short warmup we start to investigate how the split property interacts with natural constructions like direct sums and tensor products.  
\begin{proposition}\label{prop: unitary Equivalence of SQVNAs}
Let \((\mathcal{H}_i)_{i \in \mathcal{I}}\) be a family of complex Hilbert spaces and \(H_i \subseteq \mathcal{H}_i\) subspaces.
Then the map
\[
\mathcal{R}(\bigoplus_{i \in \mathcal{I}} H_i) \to \bigotimes_{i \in \mathcal{I}} \mathcal{R}(H_i),\ W(\bigoplus_i \xi_{i}) \mapsto \bigotimes_iW(\xi_{i}) 
\]
where almost all \(\xi_i = 0\) extends to a spatial isomorphism induced by the unique unitary mapping
\[
e^{\bigoplus_i a_i}_\otimes \mapsto \bigotimes_i e^{a_i}_\otimes,\ \text{with } a_i = 0 \text{ almost everywhere.}
\]
The infinite tensor product of Hilbert spaces is constructed with respect to the Fock vacuum vectors \(\Omega_i \coloneqq e_\otimes^{0_i}\).
\end{proposition}
\begin{proof}The existence of the unitary \(u\) is in \cite[2.3]{Gui72}, but basically just follows from the fact that the elements \(e_\otimes^{\bigoplus_ia_i}\) and \(\bigotimes_i e_\otimes^{a_i}\) are total in their respective spaces.
Now one easily checks for \(\xi_i = 0,\ a_i = 0\) a.\,e.
  \[
  \begin{aligned}
     uW(\bigoplus_i \xi_i)u^* \bigotimes e_\otimes^{a_i} &= uW(\bigoplus_i \xi_i)e_\otimes^{\oplus_ia_i} = ue^{-\frac{1}{4}\|\bigoplus_i \xi_i\|^2}e^{\frac{i}{\sqrt{2}}\langle \bigoplus_i \xi_i, \bigoplus_i a_i\rangle} e_\otimes^{\bigoplus_i \frac{i}{\sqrt{2}}\xi_i + a_i}\\
     &= \prod_i e^{-\frac{1}{4}\|\xi_i\|^2}e^{\frac{i}{\sqrt{2}}\langle\xi_i, a_i\rangle}\bigotimes_i e_\otimes^{\frac{i}{\sqrt{2}}\xi_i + a_i} = \bigotimes_iW(\xi_i)\bigotimes e_\otimes^{a_i}
  \end{aligned}
  \]
where we used again the totality of the vectors \(\bigotimes e_\otimes^{a_i}\) \cite{Gui72}. The result follows, 
as the operators \(W(\bigoplus_i \xi_i)\ (\text{resp.\ } \bigotimes_i W(\xi_i))\) generate \(\mathcal{R}(\bigoplus_{i \in \mathcal{I}} H_i)\ (\text{resp.\ } \bigotimes_i \mathcal{R}(H_i))\).
\end{proof}
\begin{lemma}\label{lemma:DirectSums}
  Let \(K_1 \subseteq H_1\), \(K_2 \subseteq H_2\) be standard subspace inclusions in \(\mathcal{H}_1, \mathcal{H}_2\) respectively.
  \[
       \text{Both inclusions are split} \iff K_1 \oplus K_2 \subseteq H_1 \oplus H_2 \text{ is split}.
  \]
\end{lemma}
\begin{proof}
   Let \(L_1\) and \(L_2\) be intermediate factorial type \rom{1} subspaces of \(K_1 \subset H_1\) and \(K_2 \subset H_2\) respectively. 
   Then \(L_1 \oplus L_2\) is also factorial type \rom{1}, because \(\mathcal{R}(L_1 \oplus L_2) \cong \mathcal{R}(L_1) \otimes \mathcal{R}(L_2)\). The proof of the opposite implication is more complicated because an interpolating type I space for an inclusion of direct sums does not have to be a direct sum. However, a direct sum interpolating space always exists -- we will prove this a bit later in \ref{remark: proof of reverse implication of direct sums}.
\end{proof}
Of course a similar result does not hold for infinite direct sums: Take a nontrivial type \rom{1} factorial standard subspace \(H \subset \mathcal{H}\). Then
\[
\overline{\bigoplus_{n \in \mathbb{N}} H} \subset \overline{\bigoplus_{n \in \mathbb{N}} \mathcal{H}}
\]
is not type \rom{1} anymore based on the characterisation \ref{th: type one equivalent conditions}.
Now for tensor products it is not easy to determine whether the split property is inherited as we will see now.
One defines the tensor product for two standard subspaces \(K \subset \mathcal{K}, H \subset \mathcal{H}\) as follows:
Define the closed, densely defined, anti-linear involution \(S \coloneqq S_K \otimes S_H\) and set 
\[
K \otimes H \coloneqq \{\xi \in \dom (S)\ |\ S \xi = \xi\} \subset \mathcal{K} \otimes \mathcal{H}.
\] 
\(K \otimes H\) is standard with \(S_{K \otimes H} = S_K \otimes S_H\).
One can equivalently describe the tensor product space as \cite{LMR16}
\[
K \otimes H = \overline{\text{span}_\mathbb{R}(\{k \otimes h \ |\ k \in K,h \in H \})}.
\] 
See \cite{LMR16} for more information on tensor products of standard subspaces.
To analyse tensor products of split inclusions we first want to show that the tensor product of two type \rom{1} standard subspaces can again be type \rom{1}.
\begin{proposition}\label{prop: sequences for the tensor product type 1}
There exist sequences \((a_n)_{n \in \mathbb{N}} \subset [1, \infty),\, (b_n)_{n \in \mathbb{N}} \subset [1,\infty)\) increasing and unbounded such that 
    \[
    \sum_{\substack{\varepsilon_1, \varepsilon_2 \in \{-1, 1\}, \\ (n,k) \in \mathbb{N}^2: \\ a_n^{\varepsilon_1}b_k^{\varepsilon_2} \in [0, 1]}}  a_n^{\varepsilon_1}b_k^{\varepsilon_2}  < \infty.
    \]
\end{proposition} 
\begin{proof}
  Choose the increasing and unbounded sequences 
  \[
  a_n \coloneqq 2^{n^2} = 2^{n + \sum_{j = 1}^{n-1} 2j},\ b_n\coloneqq 2^{n(n+1)} = 2^{\sum_{j = 1}^{n} 2j},\ n \in \mathbb{N}_0.
  \]
  \begin{enumerate}[noitemsep]
    \item \(\varepsilon_1 = \varepsilon_2 = 1\):  Of course \(a_nb_k \in [0,1] \iff n = k = 0\) hence only 1 contributes to the sum.
    \item \(\varepsilon_1 = \varepsilon_2 = -1\):  Obviously \((a_n^{-1})_n\) and \((b_n^{-1})_n\) are summable with \(a_n^{-1}b_k^{-1} \in [0,1]\ \forall n,k \in \mathbb{N}_0\) and 
    \[
      \sum_{n,k \in \mathbb{N}_0}a_n^{-1}b_k^{-1} = \sum_{n}a_n^{-1} \sum_{k}b_k^{-1} < \infty.
    \]
    \item \(\varepsilon_1 = 1,\ \varepsilon_2 = -1\):
    We have 
    \begin{gather*}
          a_nb_k^{-1} = 2^{n^2-k(k+1)} \in [0,1] \iff 
          0 \ge n^2-k(k+1) = n + \sum_{j = 1}^{n-1} 2j - \sum_{j = 1}^{k} 2j \iff n \le k.
    \end{gather*}
    Now
    \[
    \begin{aligned}
          \sum_{k \ge n} 2^{-k(k+1)}  \le 2^{-n} \sum_{k \ge n} 2^{-k^2} &= 2^{-n} \sum_{k \ge 0} 2^{-k^2 - 2kn - n^2} 
          &\le 2^{-n-n^2} \sum_{k \ge 0} 2^{-k} = 2^{-n-n^2 + 1} 
    \end{aligned}
    \]
    and finally:
    \[
    \begin{aligned}
          \sum_{n \in \mathbb{N}_0}\sum_{k \ge n} 2^{n^2-k(k+1)} &= \sum_{n \in \mathbb{N}_0} 2^{n^2}\sum_{k \ge n} 2^{-k(k+1)}
          &\le \sum_{n \in \mathbb{N}_0} 2^{n^2}2^{-n^2-n+1} = \sum_{n \in \mathbb{N}_0} 2^{1-n} < \infty.
    \end{aligned}
    \]
    \item \(\varepsilon_1 = -1,\ \varepsilon_2 = 1\): Similar to 3 one observes \(a_n^{-1}b_k \in [0,1] \iff k < n\) or  \(k = n = 0\).
    Then
    \[
    \begin{aligned}
           \sum_{k \in \mathbb{N}_0}\sum_{n \ge k + 1} 2^{k(k+1)-n^2} &= \sum_{k \in \mathbb{N}_0} 2^{k^2+k} \sum_{n \ge 1} 2^{-k^2 - 2nk - n^2}
           &\le \sum_{k \in \mathbb{N}_0} 2^{k^2+k}2^{-k^2-2k} \sum_{n \ge 1} 2^{-n^2} < \infty.
    \end{aligned}
    \]
  \end{enumerate}
\end{proof}
Additionally for the spectrum of a tensor product one has:
\begin{proposition}\label{prop: spectral measure of tensor product}
  \cite[7.25]{Sch12} 
  If \(T_1\) and \(T_2\) are selfadjoint operators on \(\mathcal{H}_1\) and \(\mathcal{H}_2\), then 
  \[
  \sigma(T_1 \otimes T_2) = \overline{\sigma(T_1)\cdot \sigma(T_2)}.
  \]
\end{proposition}
For two standard subspaces \(K,H\) one of course has 
\(
\Delta_{K \otimes H} = \Delta_K \otimes \Delta_H.
\)
Now with the results above we can construct the following:
\begin{corollary}\label{corollary: tensor product of type 1 can be type 1}\noindent
  \begin{enumerate}[noitemsep]
    \item There exist type \rom{1} standard subspaces \(H_1, H_2\), such that \(H_1 \otimes H_2\) has type \rom{3}.
    \item There exist type \rom{1} standard subspaces \(H_1, H_2\), such that \(H_1 \otimes H_2\) has type \rom{1}.
\end{enumerate}   
\end{corollary}
\begin{proof}
  \begin{enumerate}[noitemsep]
    \item 
    For \(n \in \mathbb{N}\) set \(a_n = 2^n\).
    Now consider the standard subspace \(H = H_{(\lambda_n),(e_n)}\) as in \ref{ex: discrete std subspaces} corresponding to \((a_n)_n\).
    It is of type \rom{1} because the eigenvalues \((\lambda_n)_{n \in \mathbb{Z}_{\le0}}\) of \(\Delta_HE^{\Delta_H}_{[0,1]}\) are obviously summable (use condition \ref{th: type one equivalent conditions}).
    Now for \(H \otimes H\) we have \(\Delta_{H\otimes H} = \Delta_H \otimes \Delta_H\) and with \ref{prop: spectral measure of tensor product} one sees that 
    \[
    (\Delta_H \otimes \Delta_H)E_{[0,1]}^{\Delta_H \otimes \Delta_H} 
    \]
    is not trace class, because the eigenvalue \(\frac{1}{2} = 2^n2^{-n - 1}\) has infinite multiplicity and so \(H \otimes H\) is type \rom{3}.
    \item Now we construct a type \rom{1} standard subspace resulting from a tensor product; we proceed similar to 1.
    \\Let \((a_{1n})_{n \in \mathbb{N}}, (a_{2n})_{n \in \mathbb{N}}\) be the sequences from \ref{prop: sequences for the tensor product type 1}
    and consider again the subspaces \(H_i\) from \ref{ex: discrete std subspaces} with respect to \((a_{in})_n\).
    They are again type \rom{1}, because \((a_n^{-1})_n\) and \((b_n^{-1})_n\) are summable and hence \(\Delta_iE^{\Delta_i}_{[0,1]}\) is trace class.
     Now for the modular operator of \(H_1 \otimes H_2\) we have 
    \[
    \Tr\Big((\Delta_1 \otimes \Delta_2) E^{\Delta_1 \otimes \Delta_2}_{[0,1]}\Big) < \infty 
    \]
    by \ref{prop: sequences for the tensor product type 1}. Hence \(H_1 \otimes H_2\) is of type \rom{1}.
  \end{enumerate}
  \vspace{-0.9cm}
\end{proof}
\vspace{1cm}
With that corollary in mind one shouldn't expect the tensor product of two split inclusions to be split again in general, but it can happen:
\begin{example}
  Choose factorial type \rom{1} standard subspaces \(L_1, L_2\) with \(\Delta_{L_i}\) unbounded and \(L_1 \otimes L_2\) being type \rom{1} factorial (like in the proof of (2) above using the sequences from \ref{prop: sequences for the tensor product type 1}  with the value 1 not in the sequences). 
  Then by \cite[3.1]{CL25} both \(L_i\) admit nontrivial inclusions 
  \(
  K_i \subsetneq L_i \subsetneq H_i.
  \)
  Hence 
  \[
  K_1 \otimes K_2  \subsetneq H_1 \otimes H_2
  \]
  is split with intermediate type \rom{1} factor \(L_1 \otimes L_2\). 
\end{example}
It would be interesting to know if this spectral information can be interpreted geometrically as a geometric viewpoint will be helpful later.
\subsection{Quasi-split inclusions}\label{sec: quasi split inclusions}
We want to find an analogue for the quasi-split property in a standard subspace setting.
The goal is to find a definition such that in some special cases (for example \(K \subseteq K\)) the properties quasi-split and split are equivalent.
\\[2mm]
We 
 are motivated by characterisation \ref{lem: equivalent property for VNinclusion to be quasi-split}:
\(\mathcal{R}(K) \subseteq \mathcal{R}(H)\) being quasi-split is equivalent to the map
\begin{equation*}\label{eq: quasi-split equivalent condition}
  \begin{aligned}
  \mathcal{R}(K) \otimes \mathcal{R}(H)' &\to \mathcal{R}(K) \vee \mathcal{R}(H)'\\ 
  a \otimes b' &\mapsto ab'
\end{aligned}
\end{equation*}
extending to an isomorphism. 
Now using proposition \ref{prop: unitary Equivalence of SQVNAs} on this condition one receives:

\begin{proposition}\label{proposition: fock quasi-split equivalence to map extending to iso}
   Let \(K \subseteq H\) be standard subspaces.
\(\mathcal{R}(K) \subseteq \mathcal{R}(H)\) is quasi-split if and only if the map
\[
\mathcal{R}(K \oplus H') \to \mathcal{R}(K + H'),\ W(\xi \oplus \eta') \mapsto W(\xi + \eta') = W(\xi)W(\eta')
\]
extends to an isomorphism.
\end{proposition}
\begin{proof}
Note that \(W(\xi)W(\eta') = W(\xi + \eta')\), because \(K \subseteq H\) implies \(e^{-\frac{i}{2}\Im\langle \xi, \eta' \rangle} = 1\).
  Using the unitary equivalence \ref{prop: unitary Equivalence of SQVNAs} the map 
  \[
  W(\xi \oplus \eta') \mapsto W(\xi + \eta')
  \]
  extending to an isomorphism is equivalent to 
  \begin{equation}\label{eq: Weyl quasi split iso}
      W(\xi) \otimes W(\eta') \mapsto W(\xi)W(\eta')
  \end{equation}
  extending to an isomorphism, which is equivalent to the quasi-split condition, because the elements \(W(\xi),\, W(\eta')\) generate the considered von Neumann algebras:
  If \eqref{eq: Weyl quasi split iso} extends to an isomorphism of von Neumann algebras, for arbitrary \(a \in \mathcal{R}(K)\) choose a bounded net \((a_n)_n\) in the *-algebra generated by the \(W(\xi)\) with \(\slim_n a_n = a\) (possible by Kaplansky's density theorem) and
  -- as on bounded sets the \(\sigma\)-strong and strong topologies coincide -- observe:
  \[
  a \otimes W(\eta') = (\slim_n a_n) \otimes W(\eta') = \slim_n (a_n \otimes W(\eta')) \mapsto \slim_n (a_n W(\eta')) = aW(\eta').
  \]
  Doing the same on the right side we find for arbitrary \(a, b'\)
  \[
  a \otimes b' \mapsto a b'.
  \]
  So the map \(a \otimes b' \mapsto ab'\) also extends to an isomorphism. The other direction is clear.
\end{proof}
This suggests one should inspect the inner and outer direct sum of two standard subspaces and how they interact with each other in more detail.
\begin{proposition}\label{prop: map T bounded iff space closed}
   Let \(X, Y \subseteq \mathcal{H}\) be closed real subspaces with \(X \cap Y = \{0\}\). The real linear map
  \[
  A: \dom(A) \coloneqq X + Y \to X \oplus Y \subseteq \mathcal{H} \oplus \mathcal{H},\ x + y \mapsto x \oplus y
  \]
  is closed. Furthermore \(A\) is bounded if and only if \(X + Y = \overline{X + Y}\).
\end{proposition}
\begin{proof} The assumption assures \(A\) is well defined.
  We prove closedness:
  Let \((v_n)_n \subset \dom(A)\) be a sequence with \(v_n \to v\), \(Av_n \to w\). By assumption there is a unique decomposition \(v_n = x_n + y_n\) and \(w = x \oplus y \in X \oplus Y\) (note \(X \oplus Y\) is complete by the closedness of \(X,Y\)).
  By assumption
  \[
  A(v_n) = x_n \oplus y_n \to x \oplus y.
  \]
  Hence \(x_n \to x\), \(y_n \to y\) and
 \(x_n + y_n \to x + y = v\) and \(v \in \dom(A)\) with \(Av = A(x+y) = x \oplus y = w\), \ie \(A\) is closed.
  Now let \(X + Y = \overline{X + Y}\). Hence \(A\) is defined on a Banach space and closed, \ie bounded by the closed graph theorem.
  Conversely a bounded and closed operator \(A\) satisfies \(\dom(A) = \overline{\dom(A)}\).
\end{proof}
Later we are particularly interested in cases where the sum \(K + H'\) is closed. A sufficient condition for this is the \textit{angle operator} \(E_KE_{H'}\) being compact.
We will introduce the necessary tools now. 
\\[2mm]
The {\it minimal angle} between two closed real subspaces \(X,Y \subseteq \mathcal{H}\) is defined as the unique \(0 \le \theta_{X, Y} \le \pi/2\) such that 
\[
  \cos \theta_{X, Y} = \sup_{\substack{x \in X, y \in Y \\ \|x\| = \|y\| = 1}} \Re\langle x,y \rangle.
\]  
See \cite{IM95} for a finite dimensional setting.
With \(E_X, E_Y\) the real orthogonal projections with range \(X,Y\) respectively we have 
\[
\cos \theta_{X, Y} = \sup_{\substack{x \in X, y \in Y \\ \|x\| \le 1, \|y\| \le 1}} \Re\langle x,y \rangle = \sup_{\substack{x,y \in \mathcal{H} \\ \|x\| \le 1, \|y\| \le 1}} \Re\langle E_Xx,E_Yy \rangle = \|E_XE_Y\| = \|E_YE_X\|.
\]
The following is probably already well known, but we give a nice proof here.
\begin{proposition}\label{prop: equivalent conditions for sum of closed subspaces closed}
  Let \(X, Y \subset \mathcal{H}\) be closed real subspaces with \(X \cap Y = \{0\}\).
  Then
  \[ E_XE_Y \text{ is compact} \implies
    \cos\theta_{X,Y} < 1 \iff 
    X + Y = \overline{X + Y}.
    \]
\end{proposition}
\begin{proof}
For the first implication assume \(\cos \theta_{X,Y} = 1\), we show \(E_X\big|_Y\) is not compact. We have \(\|E_XE_Y\| = \|E_X\big|_Y\| = 1\).
Let \((y_n)_n \subset Y, \|y_n\| = 1\) be a sequence with \(\lim_n\|E_Xy_n\| = 1\). Now 
\[
\|y_n-E_Xy_n\|^2 = \|y_n\|^2 + \|E_Xy_n\|^2 - 2\|E_Xy_n\|^2 \to 0,
\]
hence \((1-E_X)y_n \to 0\). Assume there is a subsequence \((\tilde{y}_n)_n\) of \((y_n)_n\) such that \(E_X\tilde{y}_n\) converges.
As \(X\) is closed we have \(E_X\tilde{y}_n \to x \in X\). Furthermore using
\[
(1-E_X)\tilde{y}_n = \tilde{y}_n - E_X \tilde{y}_n \to 0
\]
and \(E_X \tilde{y}_n \to x\) we have \(\tilde{y}_n \to x\). But, as \((\tilde{y}_n)_n \subset Y\) and \(Y\) is closed, \(x \in Y\). A contradiction as \(X \cap Y = \{0\}\), so \(E_Xy_n\) does not have a convergent subsequence, \ie \(E_X\big|_Y\) is not compact.
\\[0.5em]
To prove the equivalence \(
    \cos\theta_{X,Y} < 1 \iff 
    X + Y = \overline{X + Y}
    \) we will use a result by Kober \cite{Kob40}:
\begin{theorem}
  Let \(X, Y \subset \mathcal{H}\) be closed real subspaces with \(X \cap Y = \{0\}\). Then
\[
X + Y = \overline{X + Y} \iff \exists\ c > 0:\ \forall x\in X, y \in Y: \|x\| \le c\|x + y \|.
\]
\end{theorem}
To show \(\cos \theta_{X,Y} < 1 \implies X + Y = \overline{X + Y}\) choose \(c = \frac{1}{1 - \cos\theta_{X,Y}}\).
and assume \(x \neq 0 \neq y\), as those cases are trivial.
Then 
\[
\begin{aligned}
  c\|x+y\|^2 &= \frac{\|x\|^2 + \|y\|^2 + 2\Re\langle \frac{x}{\|x\|},\frac{y}{\|y\|}\rangle\|x\|\|y\|}{1 - \cos \theta_{X,Y}} \\
&\ge \|x\|^2\frac{1 + \frac{\|y\|^2}{\|x\|^2} - 2\big|\Re\langle \frac{x}{\|x\|},\frac{y}{\|y\|}\rangle\big|\frac{\|y\|}{\|x\|}}{1 - \cos \theta_{X,Y}}\\
&\ge \|x\|^2\frac{1 + \frac{\|y\|^2}{\|x\|^2} - 2\cos \theta_{X,Y}\frac{\|y\|}{\|x\|} + (\cos \theta_{X,Y})^2 - \cos \theta_{X,Y}}{1 - \cos \theta_{X,Y}} \\
&= \|x\|^2\frac{\big(\frac{\|y\|}{\|x\|} - \cos \theta_{X,Y}\big)^2+ 1 - \cos \theta_{X,Y}}{1 - \cos \theta_{X,Y}} \ge \|x\|^2.
\end{aligned}
\]
Finally, if \(X + Y = \overline{X + Y}\) let \((x_n)_n \subset X, (y_n)_n \subset Y, \|x_n\|= \|y_n\| = 1\) be sequences with \(\Re\langle x_n,y_n\rangle \to \cos\theta_{X,Y}\).
By Kober's criterion there is \(c > 0\) such that 
\[
1 = \|x_n\|^2 \le c\|x_n - y_n\|^2 \le (c+\frac{1}{2})\|x_n - y_n\|^2 = 2(c+\frac{1}{2}) - 2(c+\frac{1}{2}) \Re\langle x_n,y_n\rangle. 
\]
Taking the limit and rearranging one has
\[
\cos \theta_{X,Y} \le \frac{2c}{2c + 1} < 1.
\]
\end{proof}
Now we finally define the quasi-split property for standard subspaces. 
\begin{definition}\label{definition: quasi-split}
  Let $K \subseteq H$ be standard subspaces.
  \begin{enumerate}[noitemsep]
    \item \(K \subseteq H \subset \mathcal{H}\) is called {\it quasi-split}, if the real linear map
  \[
  T: \mathcal{H} \oplus \mathcal{H} \supset K \oplus H' \to K + H',\ k \oplus h' \mapsto k+h'
  \]
   is injective and \(E_KE_{H'} \in \mathcal{L}^2(\mathcal{H})\).
\item \(K \subseteq H\) is called {\it Fock quasi-split} if \(\mathcal{R}(K) \subseteq \mathcal{R}(H)\) is quasi-split as an inclusion of von Neumann algebras.
  \end{enumerate}
\end{definition}
Note that the map \(T\) in \ref{definition: quasi-split} is injective if and only if \(K \cap H' = \{0\}\). Furthermore using  \ref{prop: map T bounded iff space closed} and \ref{prop: equivalent conditions for sum of closed subspaces closed} the assumptions ensure \(K + H' = \overline{K + H'}\) and that \(T^{-1}\) is bounded.
In addition \(T\) is symplectic (\ie \(\Im \langle Tx, Ty\rangle = \Im \langle x, y\rangle\)) as \(K \subseteq H\).
\begin{remark}
  The angles are directly influenced by properties of the standard subspaces and the modular operators: 
  \begin{enumerate}[noitemsep]
  \item For factorial \(H\) we have:
  \[
  \begin{aligned}
      P_H \text{ is bounded} &\iff 1 \notin \sigma(\Delta_H) \iff H + H' = \mathcal{H} \iff \cos\theta_{H,H'} < 1.
  \end{aligned}
  \]
  In particular type \rom{1} factorial \(H\) satisfies \(\cos\theta_{H,H'} < 1\).
  \item In general one has: \(\Delta_H\) is bounded \( \iff H + iH = \mathcal{H}\) \(\iff\) \(\cos \theta_{H, iH} < 1\).
  \item For an inclusion \(K \subseteq H\) the quasi-split property implies \(\cos\theta_{K,H'} < 1\).
\end{enumerate}
\end{remark}
We want to investigate the interplay of this quasi-split definition with the other split properties.
For the following definition see \cite[Vol. \rom{1}]{Tak02}.
\begin{definition}
  Let \(\{\pi_i, \mathcal{H}_i\}, i = 1,2\) be two representations of a C*-algebra \(A\). They are called quasi-equivalent if and only if
  there is an isomorphism of the associated von Neumann algebras \(\varphi: \pi_1(A)'' \to \pi_2(A)''\) such that 
  \[
  \varphi(\pi_1(x)) = \pi_2(x)\ \ \forall x \in A.
  \]
\end{definition}
Note that in general quasi-equivalence is weaker than the isomorphism being implementable by a unitary.
Further we will need the following result by Araki and Yamagami \cite{AY82}. For a recent discussion of this criterion in the context of standard subspaces and modular theory, see also \cite[Section~3]{CS25}.
\begin{theorem}\label{th: Araki Yamagami}
  Let \(V\) be a complex vector space with a conjugate linear involution \(\Gamma\) and a (indefinite) sesquilinear form \(\gamma: V \times V \to \mathbb{C}\) satisfying \(\gamma(\Gamma x,\Gamma y) = -\gamma(y, x)\).
  Further let \(s_1, s_2\) be two positive semi-definite hermitian sesquilinear forms on \(V\) such that for \(i = 1,2\)
  \[
  \gamma(x,y) = s_i(x,y) - s_i(\Gamma y, \Gamma x).
  \]
  Define 
  \[
  \langle x,y \rangle_i \coloneqq s_i(x,y) + s_i(\Gamma y, \Gamma x).
  \]
  Then the with \(s_i\) associated quasi-free states on the self dual CCR algebra \(\mathcal{A}(V,\Gamma, \gamma)\) induce quasi-equivalent GNS representations of the Weyl algebra \(\mathcal{W}(\Re(V), \gamma)\) where \(\Re(V) \coloneqq \{ x \in V : \Gamma x = x\}\), if and only if 
   \begin{enumerate}[noitemsep]
    \item The on \(V\) induced topologies of \(\langle \cdot, \cdot \rangle_i\) coincide.
    \item Let \(X \coloneqq \{x \in V : \langle x,x\rangle_1 = 0\}\). Complete the quotient \(V \slash X\) with respect to the induced norm of a sesquilinear form \(\langle \cdot, \cdot \rangle_0\) inducing the same topology as \(\langle \cdot, \cdot \rangle_1\) and define the operators \(A_i\) by   
    \[
    s_i(x,y) = \langle x,A_iy\rangle_0.
    \]
    Then \(A_1^{1/2} - A_2^{1/2} \in \mathcal{L}^2(\overline{V \slash X})\) is Hilbert-Schmidt on the quotient Hilbert space.
  \end{enumerate}
\end{theorem}
For more information on the GNS construction of the Weyl algebra over a general (possibly degenerate) symplectic space we refer to \cite{BHR04}.
We will also need the following:
  \begin{theorem}\label{theo: Powers Stormer}(Powers, St{\o}rmer \cite[4.1]{PS70})\\
    Let \(A, B \ge 0\) be positive, bounded operators on some Hilbert space. Then
    \[
    \|\sqrt{A}- \sqrt{B}\|_2^2 \le \|A-B\|_1
    \]
  \end{theorem}
  \noindent
  We state some helpful observations before proving the main result.
  \begin{lemma}\label{lemma: equivalent of two norms needed for AY}
    Let $K \subseteq H$ be standard subspaces such that $K \cap H' = \{0\}$ and $E_KE_{H'}$ is compact.
    Then the norms on the real vector space \(K + H'\) induced by the real scalar products
  \[
  \begin{aligned}
      t_1(k_1 \oplus h_1', k_2 \oplus h_2') &= \Re \langle k_1, k_2 \rangle + \Re \langle h_1', h_2'\rangle \\
      t_2(k_1 \oplus h_1', k_2 \oplus h_2') &= \Re \langle k_1 + h_1', k_2 + h_2'\rangle.
    \end{aligned}
  \]
  are equivalent.
  \end{lemma}
  \begin{proof}
    We show there exist constants \(c, C > 0\) such that \(ct_1(x,x) \le t_2(x,x) \le Ct_1(x,x)\).
  A finite upper bounding constant is always possible using the AM-GM inequality:
  \[
  \begin{aligned}
      \frac{ t_2(k \oplus h',k \oplus h') }{t_1(k \oplus h',k \oplus h')} = \frac{\|k + h'\|^2}{\|k\|^2 + \|h'\|^2}
      \le 1 + \frac{2\|k\|\|h'\|}{\|k\|^2+\|h'\|^2} \overset{\text{AM-GM}}{\le} 1 + 1, \quad \forall\ k \in K,\, h' \in H'.
  \end{aligned}
  \]
  The existence of a lower bound greater than 0 requires compactness:
  Assume there are sequences \((k_n)_n \subset K, (h_n')_n \subset H'\) such that 
  \[
  \frac{\|k_n + h_n'\|^2}{\|k_n\|^2 + \|h'_n\|^2} \to 0
  \]
  Then for big enough \(n\) all \(k_n\) are not zero. Hence expanding by \(\|k_n\|^{-2}\) we receive two new sequences (denoted by the same symbols \(k_n, h_n'\)) with normed \(k_n\) such that 
  \[
  \frac{\|k_n + h_n'\|^2}{1 + \|h_n'\|^2} \to 0
  \]
  \((h_n)_n\) is bounded and does not converge to 0, as if not, both cases imply the contradicting limit
  \[
   \frac{\|k_n + h_n'\|^2}{1 + \|h_n'\|^2} \to 1.
  \]
  Therefore, \(\|k_n + h_n'\|^2 \to 0\). The reverse triangle inequality yields \(\|h_n'\| \to 1\) and by expressing \(\|k_n + h_n'\|^2\) in terms of scalar products we find \(\Re \langle k_n, h_n'\rangle \to -1\). Now 
  \[
  \|k_n + \frac{h_n'}{\|h_n'\|}\|^2 = 2 + \frac{2}{\|h_n'\|}\Re\langle k_n, h_n'\rangle \to 0,
  \]
  because both \(1 / \|h_n'\|\) and \(\Re \langle k_n, h_n'\rangle \) converge.
  But this is a contradiction to the angle between \(K\) and \(H'\) being positive, which is ensured by the compactness of \(E_KE_{H'}\) (see \ref{prop: equivalent conditions for sum of closed subspaces closed}).
  \end{proof}

  \begin{lemma}\label{lemma: intermediate factorial type 1 subspace from intermediate type 1}
  Let $K \subseteq H$ be standard subspaces with $K \cap H' = \{0\}$. Then 
  \[
  K \subseteq H \text{ is split} \iff \exists M \text{ with } K \subseteq M \subseteq H,\, \dim \mathcal{Z}(M) < \infty,\, M \text{ is type } \rom{1}.
  \]
\end{lemma}
\begin{proof}
  (\(\Rightarrow\)) is trivial. Conversely let $M$ be an intermediate type \rom{1} subspace with $\dim \mathcal{Z}(M) < \infty$.
  By \ref{th: type one equivalent conditions} we have $[E_M,i] \in \mathcal{L}^2$. 
By assumption $K \cap H' \cap M' \subseteq K \cap H' = \{0\}$. Hence the finite-dimensionality of
$K\cap M'\subseteq \mathcal{Z}(M)$ implies there is a finite dimensional subspace
$F\subseteq H$ such that \[
K \cap M'\cap F'=\{0\}.
\]
With $N\coloneqq M+F$, we thus have $K\cap N'=\{0\}$.
Further, $E_{M^\perpR \cap N} = E_N-E_M$ has finite rank, so $[E_N,i] = [E_N - E_M,i] + [E_M,i]\in\mathcal L^2$
and $\dim \mathcal{Z}(N) < \infty$.
Now
\[
    L\coloneqq K\oplus_\mathbb{R}
    \bigl(N\ominus_{\mathbb R}(K+\mathcal{Z}(N))\bigr)
    =K\oplus_\mathbb{R}
    \bigl(N\cap (K+\mathcal{Z}(N))^\perpR\bigr)
\]
is closed. $K\cap \mathcal{Z}(N)=\{0\}$ gives
\(
N = L + \mathcal{Z}(N)
\)
and \(L \cap \mathcal{Z}(N) = \{0\}\).
Hence
\[
    L\cap L'=L\cap(L+\mathcal{Z}(N))'=L\cap N'=L\cap \mathcal{Z}(N)=\{0\},
\]
proving factoriality.
As $K\subseteq L\subseteq H$, the subspace $L$ is standard,
and since \[
E_L-E_M = (E_L - E_N) + (E_N - E_M)
\]
has finite rank, $[E_L,i] = [E_L - E_M,i] + [E_M,i] \in\mathcal L^2$.
By \ref{th: type one equivalent conditions}, $L$ is of type $\rom{1}$.
\end{proof}
\begin{lemma}\label{lemma: split from special complex linear projection}
  Let $K \subseteq H$ be standard subspaces satisfying $K\cap H'=\{0\}$. If there is a complex linear orthogonal projection $q$
with 
\[
(1-q)E_K \in \mathcal{L}^2, \quad q(1-E_H) \in \mathcal{L}^2,
\]
then $K \subseteq H$ is split.
\end{lemma}
\begin{proof}
  Write  $X \coloneqq K^\perpR \cap H$.
  Using $1-E_X = 1 - E_H + E_K$ and $E_XE_{K} = 0$ we have 
\[
E_{X}q(1-E_{X}) = E_{X}(q-1)E_K + E_Xq(1-E_H) \in \mathcal{L}^2.
\]
Then with $d=E_K+E_{X}qE_{X}$ this gives
\[
\begin{aligned}
  d-d^2 = \big(E_{X}q(1-E_{X})\big)\big(E_{X}q(1-E_{X})\big)^* \in \mathcal{L}^1 \subseteq \mathcal{L}^2.
\end{aligned}
\]
 Similarly 
\begin{align*}
  q-d
=(q-1)E_K+q(1-E_H)
  + (1-E_X)qE_X \in\mathcal L^2.
\end{align*}
Now the estimate
\[
    \bigl|\chi_{[\frac{1}{2},1]}(t)-t\bigr|
    \leq 2(t-t^2),\qquad 0\leq t\leq 1,
\]
gives $p-d\in\mathcal L^1$ for
$p=E_{[\frac{1}{2},1]}(d)$. Hence $p-q = (p-d) - (q-d)\in\mathcal L^2$ and 
as \(q\) is complex-linear 
\(
[p,i] = [(p-q),i] \in \mathcal{L}^2.
\)

As $d$ acts as the identity on $K$ and
vanishes on $H^{\perp_{\mathbb R}}$, the space $M=\Ran(p)$
satisfies $K\subseteq M\subseteq H$.
Now for $z\in \mathcal{Z}(M)$ we have $pz=z$ and $iz \in M^\perpR$ gives $piz=0$,
so $[p,i]z=-iz$. Together with $[p,i] \in \mathcal{L}^2$ this implies $\dim \mathcal{Z}(M) < \infty$. 
By \ref{th: type one equivalent conditions} $M$ is type \rom{1}. Now \ref{lemma: intermediate factorial type 1 subspace from intermediate type 1} gives the split property.
\end{proof}
  \noindent
  The next theorem will clarify the relations between the different split properties.
\begin{theorem}\label{theo: new quasi-split Fock quasi-split relations}
  Let \(K \subseteq H\) be standard subspaces.
  \begin{enumerate}[noitemsep]
    \item $K \subseteq H \text{ is split} \implies K \subseteq H \text{ is quasi-split}.$
    \item 
    \(
    K \subseteq H \text{ is split} \iff K \subseteq H \text{ is Fock split} \iff K \subseteq H \text{ is Fock quasi-split}.
    \) 
    \item If \(K \subseteq H\) is quasi-split with \(E_KE_{H'} \in \mathcal{L}^1\), then \(K \subseteq H\) is split.
  \end{enumerate}
\end{theorem} 
\begin{proof}\noindent
  \begin{enumerate}[noitemsep]
      \item[\textit{(a)}] Let \(K \subseteq H\) be split with intermediate factorial type \rom{1} standard subspace \(L\).
    Using \(K \subseteq L \subseteq H\) and \(H' \subseteq L' \subseteq K'\) one has 
    \[
    K \cap H' \subseteq L \cap H' \subseteq L \cap L' = \{0\},
    \]
    and \(E_KE_{H'} = E_KE_LE_{L'}E_{H'} \in \mathcal{L}^2(\mathcal{H})\), as \(E_LE_{L'} \in \mathcal{L}^2(\mathcal{H})\);
    hence \(K \subseteq H\) is quasi-split.
    \end{enumerate}
     To apply \ref{th: Araki Yamagami} we make some preparations first:
     On the complex space \(V = K + iK \oplus H' + iH'\) define for \(k_j \in \mathbb{C}K, h'_j \in \mathbb{C}H',\, j = 1,2\) the scalar products
  \[
  \begin{aligned}
      s_1(k_1 \oplus h'_1, k_2 \oplus h'_2) &\coloneqq \langle k_1, k_2 \rangle + \langle h'_1, h'_2\rangle, \\
      s_2(k_1 \oplus h'_1, k_2 \oplus h'_2) &\coloneqq \langle k_1 + h'_1,  k_2 + h'_2\rangle,
    \end{aligned}
  \]
  where \(\langle \cdot, \cdot \rangle\) is the scalar product of \(\mathcal{H}\).
    Let \(\Gamma \coloneqq S_K \oplus S_{H'}\) be the canonical conjugation on \(\mathbb{C}K \oplus \mathbb{C}H'\). Further set 
    \[
    \gamma(x,y) \coloneqq s_1(x,y) - s_1(\Gamma y,\Gamma x),\ x,y \in V.
    \]
    Then of course \(\gamma(\Gamma x,\Gamma y) = -\gamma(y, x)\) is satisfied.
    Writing \(k_j \coloneqq k_{j1} +i k_{j2} \in \mathbb{C}K\), \(\overline{k_j} \coloneqq k_{j1} -ik_{j2}\) and analogously denoting elements in \(\mathbb{C}H'\), one easily calculates
    \[
      \gamma(k_1 \oplus h'_1, k_2 \oplus h'_2)
      = \langle k_1, k_2\rangle + \langle h'_1, h'_2 \rangle
      - \langle \overline{k_2}, \overline{k_1}\rangle - \langle \overline{h'_2}, \overline{h'_1}\rangle.
    \]
    and
    \[
    \begin{aligned}
          s_2(k_1 \oplus h_1', k_2 \oplus h'_2) &- s_2(\overline{k_2} \oplus \overline{h'_2}, \overline{k_1} \oplus \overline{h'_1})\\
          &= \langle k_1, k_2 \rangle + \langle k_1, h'_2\rangle + \langle h'_1, k_2 \rangle + \langle h_1', h_2' \rangle\\
          &\ \ \ - \langle \overline{k_2},\overline{k_1}\rangle - \langle \overline{k_2}, \overline{h'_1} \rangle - \langle \overline{h_2'}, \overline{k_1} \rangle - \langle \overline{h_2'}, \overline{h_1'} \rangle.
    \end{aligned}
    \]
Now because of \(H' \subseteq K'\) we get \(\langle k_1, h_2' \rangle - \langle \overline{h_2'}, \overline{k_1}\rangle = \langle h_1', k_2 \rangle - \langle \overline{k_2}, \overline{h_1'}\rangle = 0\) by an easy calculation.
Hence \(\gamma(x,y) = s_2(x,y) - s_2(\Gamma y,\Gamma x)\).
Set \(\langle x,y \rangle_i \coloneqq s_i(x,y) + s_i(\Gamma y, \Gamma x)\).

 Now we address the second requirement in \ref{th: Araki Yamagami}.
  Note that, as \(S_K \oplus S_{H'}\) is closed, the space \(\mathbb{C}K \oplus \mathbb{C}H'\) is complete in the graph norm of \(S_K \oplus S_{H'}\), \ie \(\langle \cdot, \cdot \rangle_1\).
  Define the complex linear operator
   \[
     A_1: \mathbb{C}K \oplus \mathbb{C}H' \to \mathbb{C} K \oplus \mathbb{C}H',\ A_1 \coloneqq 
     \frac{1}{2}
     \left[
     \begin{pmatrix}
      1 & -D_K\\
      D_K & 1
     \end{pmatrix}
     \oplus 
     \begin{pmatrix}
      1 & -D_{H'}\\
      D_{H'} & 1
     \end{pmatrix}\right],
  \]
  where we identify \(k_1 + ik_2\) with \(\begin{psmallmatrix}
    k_1 \\
    k_2
  \end{psmallmatrix}\) and similar for \(H'\).
  Then \(s_1(x,x) = \langle x,A_1x\rangle_1\), as one easily checks (we show the calculation for the first direct summand): 
  \[
  \begin{aligned}
  \langle k_1 +i k_2,k_1 +i k_2\rangle &= \Re \langle k_1, k_1\rangle + Re \langle k_2, k_2\rangle - 2\Im \langle k_1, k_2 \rangle\\
  &= \Re \langle k_1, k_1 - D_K k_2 \rangle + i\Re \langle k_1, D_Kk_1 + k_2\rangle\\
  &\ \ \ \, - i\Re \langle k_1 - D_K k_2, k_2\rangle + \Re \langle D_Kk_1 + k_2, k_2\rangle\\
  &= \langle k_1 + ik_2, A_1(k_1+ik_2)\rangle \\
  &\ \ \ + \langle S_KA_1(k_1 + ik_2), S_K(k_1 + ik_2)\rangle.
\end{aligned}
  \] 
  Similarly one checks that the map \(A_2: \mathbb{C}K \oplus \mathbb{C}H' \to \mathbb{C} K \oplus \mathbb{C}H'\)
  \[
  A_2(k_1 + ik_2 \oplus h'_1 + ih'_2)\coloneqq 
  \frac{1}{2}\begin{pmatrix}
    1 & -D_K & E_K\big|_{H'}^K & 0 \\
    D_K & 1 & 0 & E_K\big|_{H'}^K \\
    E_{H'}\big|_K^{H'} & 0 & 1 & -D_{H'} \\
    0 & E_{H'}\big|_K^{H'} & D_{H'} & 1
  \end{pmatrix}
  \begin{pmatrix}
    k_1 \\
    k_2 \\
    h'_1 \\
    h'_2
  \end{pmatrix}
  \]
  satisfies \(s_2(x,x) = \langle x,A_2x\rangle_1\), by polarization we found the correct operators. 
  On \(K \oplus H'\) set \(\sigma(k_1 \oplus h_1', k_2 \oplus h_2') \coloneqq \frac{1}{2i}\gamma(k_1 \oplus h_1', k_2 \oplus h_2') = \Im \langle k_1, k_2\rangle + \Im \langle h_1', h_2'\rangle\).
  The GNS construction of \(\mathcal{W}(K \oplus H', \sigma)\) with respect to the quasi-free states \(\omega_1\) (resp.\ \(\omega_2\)) induced by \(s_1\) (resp.\ \(s_2\)), \ie
  \[
  \omega_i(W(x)) \coloneqq e^{-\frac{1}{4}s_i(x,x)}
  \]
  is unitarily equivalent to \(\mathcal{R}(K \oplus H')\) (resp.\ \(\mathcal{R}(K + H')\)),
  as the necessary Weyl relations are satisfied, the respective Fock vacuum vector \(\Omega\) is cyclic and its induced vector state coincides with \(\omega_1\) (resp.\ \(\omega_2\)).
 Now we show the remaining parts of the theorem.
  \begin{enumerate}[noitemsep]
    \item[\textit{(b)}]
    We only need to show $K \subseteq H \text{ is Fock quasi-split} \implies  K \subseteq H \text{ is split}$.
  If \(K \subseteq H\) is Fock quasi-split, \ie the map
  $
  W(k \oplus h') \mapsto W(k+h')
  $
  extends to an isomorphism of von Neumann algebras, then obviously $K \cap H' = \{0\}$ and
\ref{th: Araki Yamagami} 
gives  
$\label{eq: ideal property on difference of squareroots}
      \sqrt{A_2} - \sqrt{A_1} \in \mathcal{L}^2(\mathbb{C}K \oplus \mathbb{C}H').
 $
Let $e$ be the orthogonal projection onto the first summand of
$\mathbb C K\oplus\mathbb C H'$ with respect to
$\langle\cdot,\cdot\rangle_1$, i.e.\ $e = \begin{psmallmatrix}
  1 & 0 \\
  0 & 0
\end{psmallmatrix}$.
As $A_1$ is block--diagonal we have $[e, A_1]$ = 0, hence also $[e, \sqrt{A_1}] = 0$. Further
\[
    [e,\sqrt{A_2}]
    =[e,\sqrt{A_2}-\sqrt{A_1}]
    \in\mathcal L^2(\mathbb C K\oplus\mathbb C H').
\]
Consider the complex linear extension of $T$ from \ref{definition: quasi-split},
\[
    T \coloneqq T_\mathbb{C}:\mathbb C K\oplus\mathbb C H'\to\mathcal H,\qquad
    \xi\oplus\eta\mapsto \xi+\eta.
\]
Then $T$ is bounded and
\[
    \langle x,T^*Ty\rangle_1
    =\langle Tx,Ty\rangle
    =s_2(x,y)
    =\langle x,A_2y\rangle_1,
\]
so $T^*T=A_2$.
Write $T=u\sqrt{A_2}$ for the polar decomposition of $R$
and put $c=ueu^*$ (note $c$ is complex linear). Then
\(
    0\leq c\leq uu^*\leq 1.
\)
Thus using $u^*u\sqrt{A_2} = \sqrt{A_2}$
\begin{equation}\label{eq:fock-commutator}
    \begin{aligned}
        cT-Te
        =ueu^*u\sqrt{A_2}-u\sqrt{A_2}\,e
        =u[e,\sqrt{A_2}]
        \in\mathcal L^2(V,\mathcal H).
    \end{aligned}
\end{equation}

For $k\in K$ and $h'\in H'$ we have
\[
    (cT-Te)(k\oplus h')
    =c(k+h')-k
    =-(1-c)k+ch'.
\]
The real linear maps $\iota_K,\iota_{H'}:\mathcal H\to V$ given by
$
    \iota_K x=E_Kx\oplus0$ and 
    $\iota_{H'}x=0\oplus E_{H'}x
$
are bounded since
   \begin{equation}\label{eq: scalar product 1 identity}
      \Re \langle k_1 \oplus h_1', k_2 \oplus h_2'\rangle_1 = 2\Re \langle k_{11}, k_{21}\rangle + 2\Re \langle k_{12}, k_{22}\rangle + 2\Re \langle h'_{11}, h'_{21} \rangle + 2\Re \langle h'_{12}, h'_{22}\rangle.
  \end{equation}
The operator in~\eqref{eq:fock-commutator} is Hilbert-Schmidt, hence
\[
    (1-c)E_K = -(cT-Te)\iota_K \in \mathcal{L}^2,\qquad
    cE_{H'} = (cT-Te)\iota_{H'}\in \mathcal{L}^2.
\]
To obtain a complex linear orthogonal projection with
the same estimates, set
\[
    q=\chi_{[1/2,1]}(c).
\]
For $0\leq t\leq 1$ we have
$
    1-\chi_{[1/2,1]}(t)\leq 2(1-t)$ and $
    \chi_{[1/2,1]}(t)\leq 2t.
$
By spectral calculus, for every $x\in\mathcal H$,
\begin{align*}
    \|(1-q)E_Kx\|&\leq 2\|(1-c)E_Kx\|,\\
    \|qE_{H'}x\|&\leq 2\|cE_{H'}x\|.
\end{align*}
Squaring and summing over a real orthonormal basis
of $\mathcal H$ shows
\[
(1-q)E_K \in \mathcal{L}^2,\quad qE_{H'} \in \mathcal{L}^2.
\]
Complex linearity of $q$ gives $q(1-E_H) = -iqE_{H'}i \in \mathcal{L}^2$
and therefore \ref{lemma: split from special complex linear projection} implies split.
  \item[\textit{(c)}]
Setting \(k_1 \oplus h'_1 =  k_2 \oplus h'_2\) we calculate
\[
\begin{aligned}
  \langle k_1 \oplus h'_1, k_1 \oplus h'_1 \rangle_1 
  = 2\Re \langle k_{11}, k_{11}\rangle + 2\Re \langle h'_{11}, h'_{11}\rangle  
   + 2\Re \langle k_{12}, k_{12}\rangle + 2\Re \langle h'_{12}, h'_{12}\rangle
\end{aligned}
\]
and 
\[
\langle k_1 \oplus h'_1, k_1 \oplus h'_1 \rangle_2 = 2\Re\langle k_{11} + h'_{11}, k_{11} + h'_{11}\rangle + 2 \Re\langle k_{12} + h'_{12}, k_{12} + h'_{12}\rangle.
\]
 Hence equivalence of the norms induced by \(\langle \cdot, \cdot \rangle_i\) can be concluded from \ref{lemma: equivalent of two norms needed for AY} as by assumption $E_KE_{H'} \in \mathcal{L}^2$.
  Further we can evaluate \(\Tr_{\mathbb{C}K \oplus \mathbb{C}H'}(|A_2-A_1|) \) as 
  \[
  \frac{1}{4}\Tr_{\mathbb{C}K \oplus \mathbb{C}H'}\begin{psmallmatrix}
    \sqrt{E_KE_{H'}E_K}\big|_K^K & 0 & 0 & 0 \\
    0 &  \sqrt{E_KE_{H'}E_K}\big|_K^K & 0 & 0 \\
    0 & 0 & \sqrt{E_{H'}E_KE_{H'}}\big|_{H'}^{H'} & 0 \\
    0 & 0 & 0 & \sqrt{E_{H'}E_KE_{H'}}\big|_{H'}^{H'}
  \end{psmallmatrix}.
  \]
  Using \cite[2.2]{LX20} once more we can check \(|A_2-A_1|\) is trace class as a real linear operator. 
  By \eqref{eq: scalar product 1 identity}
  this is ensured if we assume \(E_KE_{H'} \in \mathcal{L}^1(\mathcal{H})\) since 
  \[
    |E_KE_{H'}| = \sqrt{E_{H'}E_KE_{H'}} \in \mathcal{L}^1({\mathcal{H}}),\ |E_{H'}E_K| = \sqrt{E_{K}E_{H'}E_{K}} \in \mathcal{L}^1({\mathcal{H}}).
  \]
  (Note that for a real orthonormal basis \((k_n)_n\) of \(K\) the equation \eqref{eq: scalar product 1 identity} shows the vectors \((k_n)_n, (ik_n)_n\) form an orthonormal basis of \(K + iK\) with respect to \(\Re \langle \cdot, \cdot \rangle_1\) and analogously for \(H'+ iH'\).)
  Hence using \ref{theo: Powers Stormer} we find \(\sqrt{A_2} - \sqrt{A_1} \in \mathcal{L}^2\) and applying \ref{th: Araki Yamagami} together with \textit{(b)} finishes the proof.

  \end{enumerate}
\end{proof}

\begin{remark}
  In general the isomorphism \(\mathcal{R}(K \oplus H') \to \mathcal{R}(K+H')\) above is not implementable by a unitary as the trivial inclusion \(H \subseteq H\) for factorial type \rom{1} \(H\) shows:
\[
 \mathcal{B}(\mathcal{F}_+(\mathcal{H} \oplus \mathcal{H})) \ne \mathcal{R}(H \oplus H') \simeq \mathcal{R}(H + H') = \mathcal{B}(\mathcal{F}_+(\mathcal{H})).
\]
\end{remark}

\begin{remark}\label{remark: proof of reverse implication of direct sums}
We can now also give the missing proof of the implication $\Longleftarrow$ in Lemma~\ref{lemma:DirectSums}: If $K_1\oplus K_2\subseteq H_1\oplus H_2$ is split, we have to show that both $K_1\subseteq H_1$ and $K_2\subseteq H_2$ are split. By the equivalence of the split and Fock quasi-split property (Theorem~\ref{theo: new quasi-split Fock quasi-split relations}~(b)), the assumption of $K_1\oplus K_2\subseteq H_1\oplus H_2$ being split implies that the map $W(k_1\oplus k_2\oplus h_1'\oplus h_2')\mapsto W((k_1+h_1')\oplus(k_2+h_2'))$ extends to an isomorphism of the corresponding second quantized von Neumann algebras (Proposition~\ref{proposition: fock quasi-split equivalence to map extending to iso}).
Restricting this isomorphism to the von Neumann subalgebra generated by the Weyl operators with \(k_2=h_2'=0\), we conclude that $W(k_1\oplus h_1')\mapsto W(k_1+h_1')$ extends to an isomorphism ${\mathcal R}(K_1\oplus H_1')\to {\mathcal R}(K_1+H_1')$. Hence \(K_1\subseteq H_1\) is split by Proposition~\ref{proposition: fock quasi-split equivalence to map extending to iso} and Theorem~\ref{theo: new quasi-split Fock quasi-split relations}~(b). The split property of $K_2\subseteq H_2$ follows analogously.
\end{remark}

\section{Application and examples}

\subsection{Modular nuclearity and the split property}

 Define \(p\)-nuclearity as follows (see also \cite{CL25, LS16}):  
\begin{definition}
  Let \(0 < p < \infty\). We will say a standard subspace inclusion \(K \subseteq H\) is {\it (modular) \(p\)-nuclear}
  if \(\Delta_H^{1/4}E_K \in \mathcal{L}^p(\mathcal{H})\).
\end{definition}

\begin{remark}\label{remark: nuclearity implies EKEH' L1}
   Note that 
  \(
    E_KE_{H'} = E_K\Delta_H^{1/4}\Delta_{H'}^{1/4}E_{H'}
  \)
  and 
\[
  \Delta_{H'}^{1/4}E_{H'} = \frac{\Delta_{H'}^{1/4}}{1 + \Delta_{H'}} + J_H\frac{\Delta_{H'}^{1/4}}{1 + \Delta_{H'}}.
\]
is bounded.
By the ideal property \(\Delta_{H}^{1/4}E_{K} \in \mathcal{L}^p(\mathcal{H})\) implies \(E_KE_{H'} \in \mathcal{L}^p(\mathcal{H})\).
\\[2mm]
Further \(E_KE_{H'} \in \mathcal{L}^p(\mathcal{H})\) implies 
\[
|\Delta_H^{1/4}E_K|^2 = E_K\Delta_H^{1/2}E_{K} = E_KJ_HE_K = E_KE_{H'}J_HE_K \in \mathcal{L}^{p}(\mathcal{H})
\]
and hence
\[
E_KE_{H'} \in \mathcal{L}^p(\mathcal{H}) \implies \Delta_H^{1/4}E_K \in \mathcal{L}^{2p}(\mathcal{H}).
\]
\end{remark}
This simple fact allows us to apply \ref{theo: new quasi-split Fock quasi-split relations} and arrive at the following:
\begin{corollary}\label{theo: Modular nuclearity implies split properties}
  Let \(K \subseteq H\) be a \(2\)-nuclear inclusion of standard subspaces satisfying \(K \cap H' = \{0\}\) (for instance if \(K\) or \(H\) is factorial).
  Then 
  \begin{enumerate}[noitemsep]
  \item[(a)] \(K \subseteq H\) is quasi-split.
  \end{enumerate}
  Now assume \(K \cap H' = \{0\}\) and 1-nuclearity of \(K \subseteq H\). Then
  \begin{enumerate}[noitemsep]
    \item[(b)] \(K \subseteq H\) is split.
  \end{enumerate}
\end{corollary}
\begin{proof}
  \textit{(a)}
 By the above observation \ref{remark: nuclearity implies EKEH' L1} we have \(E_KE_{H'} \in \mathcal{L}^2(\mathcal{H})\) and \(K \cap H' = \{0\}\) by assumption, hence \(K \subseteq H\) is quasi-split.
  \\[2mm]
  \textit{(b)} follows from \ref{theo: new quasi-split Fock quasi-split relations} as \(E_KE_{H'} \in \mathcal{L}^1(\mathcal{H})\) and $K \cap H'$ is assumed.
\end{proof}
Note that this proof doesn't need nuclearity results in the von Neumann algebra setting.

\subsection{\texorpdfstring{Comparing \(\Delta_H^{1/4}E_K\) and \(E_KE_{H'}\)}{Comparing Delta1/4HEK and EKEH'}}\label{subsection: comparing deltahek ekeh'}

We want to compare the nuclearity conditions \(\Delta_H^{1/4}E_K \in \mathcal{L}^1\) and \(E_KE_{H'} \in \mathcal{L}^1\) and convince ourselves that the latter in general is strictly weaker.
To do so, we will work in a very concrete environment and consider the following standard subspace
\begin{gather*}
  \mathcal{H} \coloneqq \mathcal{L}^2(\mathbb{R}, d\theta), \\
  (\Delta_0^{it}\psi)(\theta) \coloneqq \psi(\theta - 2\pi t), \\
  (J_0 \psi)(\theta) \coloneqq \overline{\psi(\theta)},\\
  H_0 = \Fix(J_0\Delta_0^{1/2}).
\end{gather*}
The space \(H_0\) is the half-line localized standard subspace in the free $U(1)$-current \cite[Sect.~1.5]{CLL26}. It can be identified with those functions \(\psi\) in the Hardy space \(\mathbb{H}^2(S_\pi)\) (where \(S_\pi = \{z \in \mathbb{C}\mid 0 < \Im (z) < \pi \}\))
satisfying \(\psi(\theta) = \overline{\psi(\theta + i\pi)}\) almost everywhere on \(\mathbb{R}\).
Conjugating with the Fourier transformation \(\mathcal{F}\) yields the equivalent description:
\begin{gather*}
  \mathcal{H} \coloneqq \mathcal{L}^2(\mathbb{R}, d\xi), \\
  (\Delta^{it}_\mathcal{F}\psi)(\xi) \coloneqq e^{-2\pi i t \xi}\psi(\xi), \\
  (J_\mathcal{F} \psi)(\xi) \coloneqq \overline{\psi(-\xi)},\\
  H_\mathcal{F} = \mathcal{F}H_0.
\end{gather*}
Now we want to study inclusions of the form \(K \coloneqq uH \subseteq H\) where \(u: \mathcal{H} \to \mathcal{H}\) is a unitary. This naturally connects to standard pairs.
\begin{definition}
  A standard pair \((H,T)\) consists of a standard subspace \(H \subseteq \mathcal{H}\) and a strongly continuous one-parameter group 
  \(T(x) = e^{ixP}\) with \(P \ge 0\) such that 
  \[
  T(x)H \subseteq H\ \  \forall x \ge 0.
  \]
  \((H,T)\) is called non-degenerate if \(P\) is injective, \ie \(T\) has no invariant vectors.
\end{definition}
By a theorem of Borchers \cite{Bor92} (here its standard subspace version \cite{Lon08}) the relation 
\[
\Delta_H^{it}T(x)\Delta_H^{-it} = T(e^{-2\pi t}x)
\]
holds  and thus induces a representation of the affine group of \(\mathbb{R}\) (on the identity component given by 
\(
e^{2\pi t}\cdot + b \mapsto T(b)\Delta^{-it}).
\)
 If it is irreducible one calls \((H,T)\) irreducible.
It turns out that up to unitary equivalence there is only one irreducible non-degenerate standard pair \cite{LL15}, which can be realised by \(H_0\) above together with the unitaries
\[
(T_0(x)\psi)(\theta) \coloneqq e^{ixe^{\theta}}\psi(\theta),\ x \in \mathbb{R}.
\]
We also need to consider endomorphisms of this non-degenerate standard pair, namely
\[
\mathcal{E}(H_0,T_0) \coloneqq \{v \in \mathcal{E}(H_0) \mid [v,T_0(x)] = 0 \ \forall x \in \mathbb{R}\}
\]
(here \(\mathcal{E}(H_0)\) denotes the set of unitaries \(v: \mathcal{H} \to \mathcal{H}\) with \(vH_0 \subseteq H_0\)).
One can describe them in terms of special holomorphic functions (\(P_0\) denotes the generator of \(T_0\)):
\[
\mathcal{E}(H_0,T_0) = \{\varphi (\ln (P_0)) \mid \varphi \in \text{Inn}_0(S_\pi)\},
\]
where \(\text{Inn}_0(S_\pi)\) denotes the set of symmetric inner functions on \(S_\pi\),
 \ie all holomorphic bounded functions \(\varphi: S_\pi \to \mathbb{C}\) that satisfy \(|\varphi(x)| = 1\) and \(\varphi(x) = \overline{\varphi(x+i\pi)}\) for almost every \(x \in \mathbb{R}\) \cite{LW11}.
The symmetry condition implies that in the middle of the strip we have 
\[
\varphi(x + \frac{i\pi}{2}) \in \mathbb{R}\ \ \forall x \in \mathbb{R}.
\]
Note the next general fact:
\begin{proposition}\cite{CLL26}
  For a given standard subspace \(H\) the map 
  \[
  B_H: \Fix (J_H) \to H, x \mapsto \sqrt{2} (1 + \Delta_H)^{-1/2}x
  \]
  is a real orthogonal isomorphism.
\end{proposition}
Now, given a symmetric inner function \(\varphi \in \text{Inn}_0(S_\pi)\) and its associated inclusion \(\varphi H_0 \subseteq H_0\) 
one can conclude:
\begin{lemma}\label{lemma: sufficient conditions for EKEH' and DeltaEK Lp} Let \(\varphi \in \text{Inn}_0(S_\pi)\) be a symmetric inner function, \(\tilde{\varphi}(x) \coloneqq \varphi(x + \frac{i\pi}{2})\) and
\(M_f\) denote the multiplication operator associated to a function \(f\). Then for $0 < p < \infty$
  \begin{enumerate}[noitemsep]
    \item \[
  \frac{\Delta_{H_0}^{1/4}}{\sqrt{1+ \Delta_{H_0}}}M_{\tilde{\varphi}} \frac{\Delta_{H_0}^{1/4}}{\sqrt{1+ \Delta_{H_0}}} \in \mathcal{L}^p(\mathcal{H}) \iff E_{\varphi {H_0}}E_{H_0'} \in \mathcal{L}^p(\mathcal{H}).
  \]
  \item
  \[
  M_{\tilde{\varphi}} \frac{\Delta_{H_0}^{1/4}}{1+ \Delta_{H_0}} \in \mathcal{L}^p(\mathcal{H}) \iff \Delta_{H_0}^{1/4}E_{\varphi H_0} \in \mathcal{L}^p(\mathcal{H}).
  \] 
  \end{enumerate}
\end{lemma}
\begin{proof}
  Write \(H \coloneqq H_0\). 
  \begin{enumerate}
    \item 
  Note that since 
  \[
  M_\varphi B_H: \Fix(J_H) \to K,\ \ \ \ J_HB_H: \Fix(J_H) \to H'
  \]
  are real orthogonal isomorphisms we can conclude:
  \[
  E_KE_{H'} \in \mathcal{L}^p(\mathcal{H}) \iff \bigl[(M_\varphi B_H)^*E_KJ_HB_H\bigr]\Big|_{\Fix(J_H)}^{\Fix(J_H)} \in \mathcal{L}^p(\Fix(J_H)).
  \]
  Now we calculate for any \(\psi_1, \psi_2 \in \Fix(J_H)\) (note \((1 + \Delta_H)^{-1/2}\) maps to \(H\) and there we have \(J_H\big|_H = \Delta_H^{1/2}\big|_H\)):
 \[
  \begin{aligned}
    \langle \psi_1, (M_\varphi B_H)^*E_{\varphi H}J_HB_H \psi_2 \rangle &=  \langle E_{\varphi H} M_\varphi B_H \psi_1, J_HB_H \psi_2 \rangle \\
    &= \langle M_\varphi B_H \psi_1, J_HB_H \psi_2 \rangle \\
    &= 2 \langle \psi_1, \frac{1}{\sqrt{1 + \Delta_H}}M_\varphi^* J_H \frac{1}{\sqrt{1 + \Delta_H}} \psi_2 \rangle \\
    &= 2 \langle \psi_1, \frac{1}{\sqrt{1 + \Delta_H}}M^*_\varphi\Delta_H^{1/4}\frac{\Delta_H^{1/4}}{\sqrt{1 + \Delta_H}} \psi_2 \rangle.
  \end{aligned}
 \]
 Because of \(M_{\varphi}^*\Delta_H^{1/4} \subseteq \Delta_H^{1/4}M_{\tilde{\varphi}}^*\) and $\Ran\Big(\frac{\Delta^{1/4}_H}{\sqrt{1+\Delta_H}}\Big) \subseteq \dom (\Delta_H^{1/4})$ we have 
 \[
  \langle \psi_1, \frac{1}{\sqrt{1 + \Delta_H}}M^*_\varphi\Delta_H^{1/4}\frac{\Delta_H^{1/4}}{\sqrt{1 + \Delta_H}} \psi_2 \rangle = \langle \psi_1, \frac{\Delta_H^{1/4}}{\sqrt{1 + \Delta_H}}M^*_{\tilde{\varphi}}\frac{\Delta_H^{1/4}}{\sqrt{1 + \Delta_H}} \psi_2 \rangle.
 \]
 $\frac{\Delta_H^{1/4}}{\sqrt{1 + \Delta_H}}M_{\tilde{\varphi}}\frac{\Delta_H^{1/4}}{\sqrt{1 + \Delta_H}}$ is $\mathbb{C}$-linear and leaves $\Fix(J_H)$ invariant. As $\mathcal{H} = \Fix(J_H) \oplus i\Fix(J_H)$ we conclude 
 \[
 \frac{\Delta_H^{1/4}}{\sqrt{1 + \Delta_H}}M_{\tilde{\varphi}}\frac{\Delta_H^{1/4}}{\sqrt{1 + \Delta_H}} \in \mathcal{L}^p(\mathcal{H}) \iff E_KE_{H'} \in \mathcal{L}^p.
 \]  
\item We have 
\[
\Delta_{H}^{1/4}E_{\varphi H} \in \mathcal{L}^p \iff \Delta_{H}^{1/4}M_{\varphi}E_{H} \in \mathcal{L}^p.
\]
We again use \(\Delta_H^{1/4}M_\varphi = M_{\tilde{\varphi}}\Delta_H^{1/4}\) and \(J_H M_{\tilde{\varphi}} = M_{\tilde{\varphi}}J_H\) (remember \(\varphi(\cdot + \frac{i\pi}{2})\) is real valued) to calculate
\[
\begin{aligned}
  \Delta_{H}^{1/4}M_{\varphi}E_{H} &= \Delta_{H}^{1/4}M_{\varphi} \Bigl(\frac{1}{1+\Delta_{H}} + J_H\frac{\Delta^{1/2}_{H}}{1+\Delta_{H}}\Bigr)\\
  &= M_{\tilde{\varphi}}\Delta_{H}^{1/4} \Bigl(\frac{1}{1+\Delta_{H}} + J_H\frac{\Delta^{1/2}_{H}}{1+\Delta_{H}}\Bigr) \\
  &= M_{\tilde{\varphi}}\frac{\Delta_{H}^{1/4}}{1+\Delta_{H}} + J_HM_{\tilde{\varphi}}\frac{\Delta^{1/4}_{H}}{1+\Delta_{H}}.
\end{aligned}
\]
Now this operator is \(\mathcal{L}^p\) if and only if its complex linear and antilinear part are in \(\mathcal{L}^p\), which is the case if and only if 
\[
M_{\tilde{\varphi}}\frac{\Delta_{H}^{1/4}}{1+\Delta_{H}} \in \mathcal{L}^p.
\] 
\end{enumerate}
\end{proof}
\begin{remark}\label{remark: EHEH' Delta14EH sufficient conditions for Lp}
Firstly, note
  \[
  \frac{\Delta_H^{1/2}}{1 + \Delta_H} \in \mathcal{L}^p \implies 2\frac{\Delta_H^{1/2}}{1 + \Delta_H} \Bigl(\frac{\Delta_H^{1/2}}{1 + \Delta_H} + \frac{1}{1 + \Delta_H}J_H\Bigr) = E_HE_{H'} \in \mathcal{L}^p.
  \]
  Secondly, to conclude 
  \[
  \Delta_H^{1/4}E_H = \frac{\Delta_H^{1/4}}{1 + \Delta_H} + J_H\frac{\Delta_H^{1/4}}{1 + \Delta_H} \in \mathcal{L}^p
  \]
   we can check the linear and antilinear part for \(\mathcal{L}^p\) separately;
  hence
  \[
  \frac{\Delta_H^{1/4}}{1 + \Delta_H} \in \mathcal{L}^p \iff \Delta_H^{1/4}E_H \in \mathcal{L}^p.
  \]
\end{remark}
\noindent
We can use this to conclude the non-equivalence of the conditions \(\Delta_H^{1/4}E_K \in \mathcal{L}^1\) and \(E_KE_{H'} \in \mathcal{L}^1\),
but remember \ref{remark: nuclearity implies EKEH' L1} where we showed in general for any \(K \subseteq H\)
\[
\Delta_H^{1/4}E_K \in \mathcal{L}^1 \implies E_KE_{H'} \in \mathcal{L}^1 \implies \Delta_H^{1/4}E_K \in \mathcal{L}^2.
\]
To do so we need: 
\begin{lemma}\cite[4.1]{Si79}\label{lemma: product of multiplication and convolution HS Simon}
  Let \(2 \le p < \infty\), \(f,g \in L^p(\mathbb{R}^n)\). Then the operator given by \(f(x)g(i\nabla)\) is in \(\mathcal{L}^p(\mathcal{H})\) (where \(\mathcal{H} = L^2(\mathbb{R}^n)\)) with 
  \[
  \|f(x)g(i\nabla)\|_p \le (2\pi)^{(n/p)}\|f\|_p\|g\|_p.
  \]
\end{lemma}
\noindent
This allows to conclude:
\begin{theorem}\label{theorem: sufficient condition for Fock split using EKEH' condition}
Let \(\varphi\) be a symmetric inner function on \(S_\pi\). Then
\[
\tilde{\varphi}(x) \coloneqq \varphi(x + \frac{i \pi }{2}) \in L^1(\mathbb{R}) \implies \varphi H_0 \subseteq H_0 \text{ is split}.
\]
\end{theorem}
\begin{proof}
  By \ref{lemma: sufficient conditions for EKEH' and DeltaEK Lp} it is sufficient to check
  \[
  \frac{\Delta_{H_0}^{1/4}}{\sqrt{1+ \Delta_{H_0}}}M_{\tilde{\varphi}} \frac{\Delta_{H_0}^{1/4}}{\sqrt{1+ \Delta_{H_0}}} \in \mathcal{L}^1,
  \]
  because then \(E_KE_{H'} \in \mathcal{L}^1\) and as both spaces are factors \cite{CL25} the inclusion is quasi-split and thus split by \ref{theo: new quasi-split Fock quasi-split relations}.
  Now as we already mentioned \(\tilde{\varphi}\) is real valued. Hence write it as 
  \(
  \tilde{\varphi} = \tilde{\varphi}_+ - \tilde{\varphi}_-
  \)
  where \( \tilde{\varphi}_\pm\) are non-negative.
  Then it suffices to check (for \(+\) and \(-\))
  \[
    \frac{\Delta_{H_0}^{1/4}}{\sqrt{1+ \Delta_{H_0}}}M_{\tilde{\varphi}_\pm} \frac{\Delta_{H_0}^{1/4}}{\sqrt{1+ \Delta_{H_0}}} \in \mathcal{L}^1,
  \]
  which is the case if and only if 
  \[
    M_{{\tilde{\varphi}_\pm}^{1/2}} \frac{\Delta_{H_0}^{1/4}}{\sqrt{1+ \Delta_{H_0}}} \in \mathcal{L}^2.
  \]
  Now conjugation with Fourier transformation yields the equivalent operators
  \[
  \sqrt{\tilde{\varphi}_\pm(i\nabla)}M_f\ \ \ \text{with}\ \ \ f(x) \coloneqq \frac{e^{-\frac{\pi x}{2}}}{\sqrt{1 + e^{-2 \pi x}}}.
  \]
  By \ref{lemma: product of multiplication and convolution HS Simon} these are \(\mathcal{L}^2\)
  if \(\sqrt{\tilde{\varphi}_\pm} \in L^2\), \ie \(\tilde{\varphi} \in L^1\).
\end{proof}
We'll need the following spaces introduced by Birman and Solomjak (see \cite{Si79}).
For \(\alpha \in \mathbb{Z}^n\) denote by \(\chi_\alpha\) the characteristic function of the cube with center \(\alpha\) and unit side length in \(\mathbb{R}^n\). Measurable \(f\) is in \(\ell^q(L^p)\) if and only if 
\[
\|f\|_{p;q} \coloneqq \Big(\sum_{\alpha} \|f \chi_{\alpha}\|_p^q\Big)^{1/q} < \infty.
\] 
In our one dimensional concrete setting above \(f \in \ell^1(L^2)\) if and only if 
\[
\|f\|_{2;1} = \sum_{\alpha \in \mathbb{Z}} \Bigg(\int_{\alpha - 1/2}^{\alpha + 1/2} |f(x)|^2 \,\mathrm{d}x \Bigg)^\frac{1}{2} < \infty.
\]
(Note that a translation of the cubes in the definition of $\|\cdot\|_{p:q}$ yields equivalent norms.)
\\[1mm]
Then a similar reasoning in \ref{theorem: sufficient condition for Fock split using EKEH' condition} above using \(\Delta_H^{1/4}E_K \in \mathcal{L}^1\) and \ref{theorem: Birman Solomjak condition} instead of \(E_KE_{H'} \in \mathcal{L}^1\) and \ref{lemma: product of multiplication and convolution HS Simon} gives the weaker implication 
\[
\tilde{\varphi}(x) \in \ell^1(L^2) \implies \varphi H_0 \subseteq H_0 \text{ is split}.
\] 
Finally we'll need:
\begin{theorem}\label{theorem: Birman Solomjak condition}
  \cite[4.5]{Si79} Let \(1 \le p \le 2\). If \(f,g \in \ell^p(L^2)\), then \(f(x)g(i\nabla) \in \mathcal{L}^p\). 
\end{theorem}
\noindent
Note the converse for \(p = 1\): 
\begin{theorem}\label{theorem: birman solom space condition necessary}
  \cite[4.7]{Si79} If \(f,g\) are non-zero with \(f(x)g(i\nabla) \in \mathcal{L}^1\), then \(f,g \in \ell^1(L^2)\). 
\end{theorem}
We want to end our discussion, by showing that in general the condition \(\Delta_{H_0}^{1/4}E_{\varphi H_0} \in \mathcal{L}^1\) is strictly stronger than \(E_{\varphi H_0}E_{H_0'} \in \mathcal{L}^1\).
To do so by \ref{theorem: birman solom space condition necessary} we only need to find an inner symmetric function \(\varphi\) such that 
\(\tilde{\varphi} \in L^1 \setminus \ell^1(L^2)\):

\begin{proposition}\label{proposition: inner symmetric function not in ell 1 L2 but in L1}
  Set
\[
c :=\sum_{k\in\mathbb Z}\operatorname{sech}(2-4k),
\]
and define
\[
N_j:=\left\lceil \frac{e^{cj}}{j^{3/4}}\right\rceil, \ \ j \in \mathbb{N}.
\]
Let $(a_n)_{n\in \mathbb{N}}$ be the sequence obtained by repeating each
positive integer $j$ exactly $N_j$ times in increasing order:
\[
(a_n)_n =
(\underbrace{1,\ldots,1}_{N_1},
\underbrace{2,\ldots,2}_{N_2},
\underbrace{3,\ldots,3}_{N_3},\ldots).
\]
Set $a_{-n}:=a_n$. Then
\[
\varphi(z)\coloneqq\exp\left(
-\sum_{k\in\mathbb Z}a_k
\operatorname{sech}\Big(z-4k-\frac{i\pi}{2}\Big)
\right)
=\exp\left(
-i\sum_{k\in\mathbb Z}a_k
\operatorname{csch}(z-4k)
\right).
\]
is an inner symmetric function on $S_\pi$ with $\tilde{\varphi} \in L^1 \setminus \ell^1(L^2)$.
\end{proposition}
\begin{proof}
Since $a_k\leq 1+|k|$, the series converges locally uniformly on
$S_\pi$. Each summand 
\[
\operatorname{sech}(z-4k-i\pi/2) = i\operatorname{csch}(z-4k)
\]
is imaginary almost everywhere for $z \in \mathbb{R}$. 
Boundedness follows because for $0 < y < \pi$
\[
\Re \big(i \operatorname{csch}(x+iy)\big) = \frac{\cosh(x)\sin(y)}{\sinh^2(x) + \sin^2(y)}> 0
\]
and hence $|\varphi| \le 1$ in $S_\pi$.
The symmetry
\(
\operatorname{csch}(z + i\pi) = -\operatorname{csch}(z)
\) for almost every $z \in \mathbb{R}$
implies that
$\varphi$ is an inner symmetric function.
Now
\[
\tilde{\varphi}(x)
=\exp\left(-\sum_{k\in\mathbb Z}
a_k\operatorname{sech}(x-4k)\right).
\]
Further set 
\[
p(x) \coloneqq \sum_{k\in\mathbb Z}\operatorname{sech}(x-4k).
\]
Since $|a_{n+1}-a_n|\leq 1$, we obtain, for fixed $n\in\mathbb Z$
and $t\in[0,4]$,
\[
\begin{aligned}
\left|\ln \tilde{\varphi}(4n+t)+a_np(t)\right|
&\leq \sum_{k\in\mathbb Z}|a_{n+k}-a_n|
       \operatorname{sech}(t-4k)\leq \sum_{k\in\mathbb Z}|k|
       \operatorname{sech}(t-4k)
\leq C,
\end{aligned}
\]
where $C>0$ is independent of $n$ and $t$. Hence
\[
e^{-C}e^{-a_np(t)}
\leq \tilde{\varphi}(4n+t)
\leq e^Ce^{-a_np(t)}.
\]
$p$ has minimum $c = p(2)$ at $2$
on $[0,4]$. Indeed, $p$ is symmetric about $2$ and strictly
convex on $[1,3]$, since
\[
\operatorname{sech}''(x)
=\operatorname{sech}(x)
\bigl(1-2\operatorname{sech}^2(x)\bigr)>0
\qquad (|x|\geq 1).
\]
For $t\in[0,4]\setminus[1,3]$,
\[
p(t)\geq\operatorname{sech}(1)
>\frac{4e^{-2}}{1-e^{-4}} = 4\sum_{k = 0}^ \infty e^{-4k+2} > 2 \sum_{k = 0}^\infty \operatorname{sech}(2 + 4k) = c.
\]
Thus, by Taylor and compactness, there exist constants
$c_1,c_2>0$ such that
\[
c+c_1(t-2)^2\leq p(t)\leq c+c_2(t-2)^2,
\qquad t\in[0,4].
\]
Using the substitution $u=\sqrt{a_n}(t-2)$
in the resulting Gaussian integrals, for $p\in\{1,2\}$, we obtain constants
$\alpha_p,\beta_p>0$ such that
\[
\alpha_p\frac{e^{-ca_n}}{a_n^{1/(2p)}}
\leq
\|\tilde{\varphi}\|_{\mathscr L^p([4n,4n+4])}
\leq
\beta_p\frac{e^{-ca_n}}{a_n^{1/(2p)}}.
\]
By the choice of the multiplicities $N_j$, it follows that
\[
\begin{aligned}
\|\tilde{\varphi}\|_{L^1(\mathbb R)}
&\leq 2\beta_1\sum_{j=1}^\infty
N_j\frac{e^{-cj}}{j^{1/2}}\leq 2\beta_1\sum_{j=1}^\infty
\left(\frac{1}{j^{5/4}}+\frac{e^{-cj}}{j^{1/2}}\right)
<\infty.
\end{aligned}
\]
On the other hand,
\[
\begin{aligned}
\|\tilde{\varphi}\|_{\ell^1(L^2)}
&\geq \sum_{n=0}^\infty
\|\tilde{\varphi}\|_{L^2([4n,4n+4])} \geq \alpha_2\sum_{j=1}^\infty
N_j\frac{e^{-cj}}{j^{1/4}} \geq \alpha_2\sum_{j=1}^\infty\frac1j
=\infty.
\end{aligned}
\]
Hence $\tilde{\varphi} \in L^1(\mathbb R)\setminus\ell^1(L^2)$.
\end{proof}
\begin{corollary}\label{corollary: irreducible standard pair inclusion which is 1 quasi-split but not 1-nuclear}
  Using $\varphi$ as in \ref{proposition: inner symmetric function not in ell 1 L2 but in L1}: The inclusion $\varphi H_0 \subset H_0$ satisfies $E_{\varphi H_0}E_{H_0'} \in \mathcal{L}^1$ (in particular it is split) but it is not 1-nuclear.
\end{corollary}
\begin{proof}
  \ref{theorem: sufficient condition for Fock split using EKEH' condition} gives $E_{\varphi H_0}E_{H_0'} \in \mathcal{L}^1$.
  In \ref{lemma: sufficient conditions for EKEH' and DeltaEK Lp} we saw 
  \[
     M_{\tilde{\varphi}} \frac{\Delta_{H_0}^{1/4}}{1+ \Delta_{H_0}} \in \mathcal{L}^p(\mathcal{H}) \iff \Delta_{H_0}^{1/4}E_{\varphi H_0} \in \mathcal{L}^p(\mathcal{H}).
  \]
  Combining this with \ref{theorem: birman solom space condition necessary} directly yields 
  \[
  \tilde{\varphi} \notin \ell^1(L^2) \implies \Delta_{H_0}^{1/4}E_{\varphi H_0} \notin \mathcal{L}^1(\mathcal{H}).
  \]
\end{proof}

\section*{Acknowledgements}
This work has been funded by the Deutsche Forschungsgemeinschaft (DFG, German Research Foundation) --- project no. 463380247 within the Heisenberg grant LE 2222/3-1 (``Quantenfelder und Operatoralgebren'').

\section*{AI statement}
AI tools have been used to develop and check some of the arguments shown in this article, including in particular finding the inner function in Proposition~\ref{proposition: inner symmetric function not in ell 1 L2 but in L1}. The full article has been written by the authors.

\AtNextBibliography{\tiny}
\printbibliography
\end{document}